\documentclass{article}
\usepackage{hyperref}
\usepackage{packages} 
\newcommand{\itai}{\ \raisebox{0.6ex}{\(\cdot\)}\hspace{-0.5ex}\kern-0.3em{-}\ }
\newcommand{\from}{\itai}
\newcommand{\half}{\dfrac{1}{2}}
\newcommand{\A}{\mathscr{A}}

\newcommand{\id}{\bar{0}}
\newcommand{\nid}{\bar{1}}
\newcommand{\fall}{\text{for all }}

\newcommand{\set}[1]{\{#1\}}
\newcommand{\vphi}{\varphi}
\newcommand{\mz}[1]{\max\set{0,#1}}
\newcommand{\blue}[1]{\textcolor{blue}{#1}}
\newcommand{\green}[1]{\textcolor{green}{#1}}
\newcommand{\red}[1]{\textcolor{red}{#1}}

\newtheorem{definition}{Definition}[section]
\newtheorem{example}{Example}[section]

\newtheorem{theorem}{Theorem}[section]

\newtheorem{lemma}{Lemma}[section]
\newtheorem{corol}{Corollary}[section]
\newtheorem{prop}{Proposition}[section]
\newtheorem{remark}{Remark}[section]

\usepackage{tikz}
\usetikzlibrary{shapes.geometric, arrows}
\tikzstyle{current}=[rectangle, minimum width=3cm, minimum height=1cm, text centered, draw=black, fill=red!30]
\tikzstyle{done}=[rectangle, rounded corners, minimum width=3cm, minimum height=1cm, text centered, draw=black, fill=green!50]
\tikzstyle{left}=[ellipse, minimum width=3cm, minimum height=1cm, text centered, draw=black]
\tikzstyle{cases}=[diamond, minimum width=3cm, minimum height=1cm, text centered, draw=black, fill=orange!30]
\tikzstyle{arrow} = [thick,->,>=stealth]
\tikzstyle{line} = [thick,-]

\title{Algebraic Model Building and Approximated Strong Completeness in Continuous Propositional Logic}
\author{
Purbita Jana\\
\small Madras School of Economics, Chennai, India\\
\small \texttt{purbita@mse.ac.in}
\and
Prateek\\
\small Indian Statistical Institute, Bangalore, India\\
\small \texttt{prateekkwatra3@gmail.com}
}

\date{ }

\begin{document}
\maketitle

\begin{abstract}
Continuous Propositional Logic (CPL) does not enjoy strong completeness with respect to its standard $[0,1]$-valued semantics; instead it satisfies an approximated strong completeness theorem: $\Gamma\vDash\varphi$ if and only if $\Gamma\vdash\varphi\itai 2^{-n}$ for every $n\in\mathbb{N}$. The known proof of this result guarantees the existence of a model of any arbitrary consistent set of formulae, without explicitly describing it. This approach contrasts with the classical setting, where the model for a maximally consistent theory admits a simple description in terms of the membership in the theory. Thus, we provide an algebraic approach to the approximated strong completeness theorem, and construct a model for any arbitrary maximally consistent theory in CPL. To this end, we introduce \emph{resolution sequence}, a sequence of formulae which mimics the binary expansion of a real number $r\in [0,1]$. Using resolution sequence, we assign a real number in $[0,1]$ to each formula and show that the assignment is indeed a well-defined evaluation satisfying the given theory. 
\end{abstract}



\section{Introduction}

Many-valued generalizations of classical propositional logic replace the two truth values $\{0,1\}$ by a richer set of truth degrees, allowing statements to be more or less true rather than simply true or false. \L ukasiewicz logic is the paradigmatic example: its algebraic semantics is given by MV-algebras \cite{CC,CDM}, and Chang's completeness theorem \cite{CC,CM} establishes weak completeness with respect to the standard MV-algebra $[0,1]$, namely,
$\models_{[0,1]}\varphi$ if and only if
$\vdash_{\L}\varphi$
Although finite strong completeness holds, strong completeness with respect to the standard $[0,1]$-semantics fails already for countably infinite sets of premises. Continuous Propositional Logic (CPL), studied by Ben~Yaacov and Pedersen \cite{IA} as the propositional fragment of continuous first-order logic \cite{BU} (see also \cite{CK,IB,BI} for the broader continuous and affine setting), is the continuous-logic counterpart of \L ukasiewicz logic and replaces exact strong completeness by an \emph{approximated} form: for every set of premises $\Gamma$ and formula $\varphi$,
$\Gamma \vDash \varphi$ if and only if
$\Gamma \vdash \varphi \itai 2^{-n}
\quad\text{for every } n\in\mathbb{N}.
$
Thus, semantic consequence is matched by syntactic consequence up to an arbitrarily small, explicitly quantified error. This approximated strong completeness theorem is optimal in the sense that exact strong completeness fails for CPL, just as it fails for standard \L ukasiewicz semantics for infinite theories.

The existing proof of approximated strong completeness for CPL is model-theoretic: consistency of a theory is shown to imply satisfiability by an ultrafilter or compactness argument in the style of continuous first-order logic, which certifies that a model exists without exhibiting one. {The proof in \cite{IB} guarantees the existence of a model,  but the proof says nothing about \emph{how} the truth value of a given formula is encoded in a consistent theory.} 
The contribution of the present paper is to give an \emph{algebraic} proof of the same theorem, and one that is, in this sense, more constructive: rather than invoking a nonconstructive existence principle for a model, we build the evaluation explicitly, digit by digit, from a given maximal theory. We work with continuous algebras, an axiomatic extension of MV-algebras by a further operation $\kappa$ that was introduced in \cite{JK} to give CPL an algebraic semantics in the manner of Mundici's treatment of \L ukasiewicz logic via MV-algebras, and we show that the machinery of filters, ideals, and a resolution sequence internal to this algebraic framework reproves approximated strong completeness without appeal to ultrafilters or to compactness.

The route to this result is algebraic. We first develop a theory of continuous filters and continuous ideals for continuous algebras, paralleling the classical theory of filters and ideals for MV-algebras, and show that they are interchangeable via the negation map. Maximal filters are characterized, as in the classical case, by a residuation condition: $M$ is maximal precisely when every element not in $M$ has some finite multiple of its negation inside $M$. On the syntactic side, we introduce the notion of a theory and show that theories correspond exactly to filters of the Lindenbaum algebra, so that maximal theories correspond to maximal filters. A weak deduction theorem is then established for the implication connective $\itai$ such that $\Gamma \cup \{\alpha\} \vdash \beta$ if and only if $\Gamma \vdash \beta \itai n\alpha$ for some $n$, mirroring the truncated-subtraction behaviour of the connective under any evaluation.

The heart of the paper is a construction, given a maximal theory $T$ and a formula $\alpha$, of a \emph{resolution sequence} $\alpha = \alpha_1, \alpha_2, \dots$ together with an associated set $V_\alpha \subseteq \mathbb{N}$, obtained by repeatedly testing membership of $\bot \itai 2^i \alpha_i$ in $T$ and subtracting $2^{-i}$ accordingly. The set $V_\alpha$ is intended, and shown, to behave exactly like the binary expansion of a real number: $\alpha \in T$ iff $V_\alpha = \varnothing$, $\neg\alpha \in T$ iff $V_\alpha = \mathbb{N}$, and $V_{\neg\alpha}$ is the digit-wise complement of $V_\alpha$, except that when $V_\alpha$ is finite with largest element $n$, the two sets together cover exactly $\{1,\dots,n\}$ and overlap only at $n$, just as the two binary expansions of a dyadic rational do.
We prove that $V_\alpha$ interacts correctly with negation, with the halving operation $\tfrac{1}{2}$, and with the connective $\itai$ under the various configurations of where $\varphi$ and $\psi$ first disagree --- this last analysis occupies the bulk of the technical work, since it requires tracking how truncation at $\itai$ can shift, cancel, or preserve digits depending on the relative size of the operands. Once these compatibility results are in place, the map $v(\alpha) := \sum_{i \in V_\alpha} 2^{-i}$ {assigns a real number to each formuala. The difficulty, and the substance of the paper, is to prove that this purely syntactic digit extraction is compatible with the connectives, so that $v$ is an evaluation. This amounts to establishing, by formal reasoning in CPL, the rules of binary arithmetic: complementation of digits for $\neg$, the shift of digits for $\tfrac12$, and the borrowing behaviour of truncated subtraction $\itai$. This assignment is shown to be a well-defined evaluation satisfying $T$, 
described in terms of $T$}, which yields the same characterization as the existing model-theoretic proof --- a set of formulae is consistent if and only if it is satisfiable, and hence semantic consequence is approximated to any precision by syntactic consequence --- but by an algebraic and constructive route.

The remainder of the paper is organized as follows. {Section~\ref{pre} recalls the continuous propositional logic and its conventions. We include it to make this paper self-contained.} Section~\ref{1} is a note on continuous algebras. We derive the condition C8 in \cite{JK} from C1-C7, shortening the definition of a continuous algebra. Section~\ref{2} develops continuous filters and ideals and their correspondence with the negation map. Section~\ref{3} introduces theories, proves the weak deduction theorem, and shows that every consistent set extends to a maximal theory whose associated filter is maximal. Section~\ref{4} constructs the resolution sequence and establishes its arithmetic behaviour under negation, halving, and $\itai$. Section~\ref{5} assembles these pieces, via the digit-agreement results of Section~\ref{4}, into the approximated strong completeness theorem and its corollary bounding the provable error by $2^{-n}$. Appendix A contains detailed proofs of selected lemmas and describes the cases that need to be considered in the relevant verifications. The remaining verifications are omitted, as they follow routinely from the methods developed in the preceding lemmas.

\section{Preliminaries}\label{pre}
We follow notations of \cite{IA} and \cite{JK} for continuous propositional logic. Formulae of CPL are built from propositional variables from a set $\mathcal{P}$ by the binary connective $\itai$ and the unary connectives $\neg$ and $\tfrac12$, so that the formulae are given by $$\vphi::= p\ |\ \vphi\from\vphi\ |\ \neg\vphi\ |\ \half\vphi,$$ $p\in\mathcal{P}$. We use the abbreviations
\[
\bot:=\neg(p\itai p),\qquad \top:=\neg\bot,\qquad 2^{-n}:=\underbrace{\tfrac12\cdots\tfrac12}_{n}\bot\quad(n\ge 0).
\]
An \emph{evaluation} is a map $v\colon\mathcal L\to[0,1]$ such that $v(\vphi\itai\psi)=\max\{0,v(\vphi)-v(\psi)\}$, $v(\neg\vphi)=1-v(\vphi)$ and $v(\tfrac12\vphi)=\tfrac12v(\vphi)$. Thus $v(\bot)=1$, $v(\top)=0$ and $v(2^{-n})=2^{-n}$. The value $0$ stands for \emph{truth}: $v$ \emph{satisfies} $\Gamma$ if $v(\gamma)=0$ for all $\gamma\in\Gamma$, and $\Gamma\vDash\vphi$ if every evaluation satisfying $\Gamma$ satisfies $\vphi$.

The axioms of CPL \cite{IA} are all instances of
\begin{multicols}{2}
\begin{enumerate}[label=A\arabic*.]
    \item $(\vphi\itai\psi)\itai\vphi$
    \item $((\chi\itai\vphi)\itai(\chi\itai\psi))\itai(\psi\itai\vphi)$
    \item $(\vphi\itai(\vphi\itai\psi))\itai(\psi\itai(\psi\itai\vphi))$
    \item $(\vphi\itai\psi)\itai(\neg\psi\itai\neg\vphi)$
    \item $\tfrac12\vphi\itai(\vphi\itai\tfrac12\vphi)$
    \item $(\vphi\itai\tfrac12\vphi)\itai\tfrac12\vphi$
\end{enumerate}
\end{multicols}
\noindent and the only rule is modus ponens: from $\vphi$ and $\psi\itai\vphi$ infer $\psi$. We write $\Gamma\vdash\vphi$ for derivability; $\Gamma$ is \emph{consistent} if $\Gamma\nvdash\bot$. Soundness ($\Gamma\vdash\vphi\Rightarrow\Gamma\vDash\vphi$) is immediate, and we shall use repeatedly the \emph{weak completeness theorem} \cite{IA,JK}: $\vDash\vphi$ if and only if $\vdash\vphi$.

\section{A note on C8}\label{1}
In our previous work \cite{JK}, we introduced continuous algebras as the algebraic semantics for the continuous propositional logic \cite{BU, IA}. The continuous algebras are defined as follows:
\begin{definition}[Continuous Algebra] \cite{JK} 
A continuous algebra is a tuple $(A,\oplus,\neg,\id,\kappa)$, where $\oplus$ is a binary operation on $A$, $\id\in A$ and $\kappa,\neg$ are unary operations on $A$ such that for all $ x,y,z\in A$, 
\begin{multicols}{2}

\begin{enumerate}[label=C\arabic*.]
    \item $x\oplus(y\oplus z)=(x\oplus y)\oplus z.$\label{C1}
    \item $x\oplus y= y\oplus x$.
    \item $x\oplus \id= x$.
    \item $\neg\neg x=x$.
    \item $x\oplus \neg\id=\neg\id$.
    \item $\neg(\neg x\oplus y)\oplus y=\neg(\neg y\oplus x)\oplus x$.\label{C6}
    \item $\kappa x=x\oplus \neg\kappa x$.\label{C7}
    \item $(\neg\kappa x\oplus \kappa y)\oplus \neg(\neg x\oplus y)=\neg \id.$\label{C8}
\end{enumerate}
\end{multicols}
\end{definition}
\ref{C1}-\ref{C6} define an MV-algebra. While \ref{C7} is a natural translation of the axioms of continuous logic, \ref{C8} has no such correspondence. In this section, we derive \ref{C8} from \ref{C7}, thus resolving a conjecture from our earlier work.

 \begin{lemma}\label{lemmac7equiv}
     Let $(A,\oplus, \neg,\id)$ be an MV-algebra. For all $x, y\in A$, the following are equivalent:
     \begin{enumerate}
         \item $x=y\oplus\neg x$
         \item $x\oplus x=\nid$ and $x\odot x=y$,
     \end{enumerate}
     where $a\odot b:=\neg(\neg a\oplus\neg b )$.
 \end{lemma}
\begin{proof}
    Assume $x,y$ satisfy $x= y\oplus\neg x$. First, we show that
     
            $$x\oplus x=x\oplus (y\oplus\neg x)
            =(x\oplus \neg x)\oplus y
            =\nid.$$
    Now, we show
        \begin{align*}
            x\odot x&=\neg(\neg x\oplus \neg x)\\
            &=\neg (\neg x\oplus \neg(y\oplus \neg x))\\
            &=\neg(\neg y\oplus \neg (x\oplus \neg y))\\
            &=\neg (\neg y\oplus \neg (y\oplus \neg x\oplus \neg y))\\
            &=\neg(\neg y\oplus \id)\\
            &=y.
        \end{align*}
    Finally, for the converse, assume $x\oplus x=\nid$ and $x\odot x=y$. Then,  
    
        $$y\oplus \neg x=\neg(\neg x\oplus \neg x)\oplus\neg x\\
        =\neg (x\oplus x)\oplus x\\
        =\id\oplus x\\
        =x.$$
\end{proof} 

\begin{lemma}\label{c8lemma}
    Let $(A,\oplus,\neg,\id)$ be an MV-algebra. The following are true for all $a,b,c\in A$. 
    \begin{enumerate}
        \item $a\le a\lor b$.\label{c8lemma1}
        \item $(a\lor b)\odot c=(a\odot c)\lor (b\odot c)$.\label{c8lemma2}
        \item $(a\lor b)\odot (a\lor b)=(a\odot a)\lor (b\odot b)$.\label{c8lemma3}
        \item If $a\le b$, then $a\odot c\le b\odot c$. \label{c8lemma4}
    \end{enumerate}
    where $x\lor y:=\neg(\neg x\oplus y)\oplus y$. 
\end{lemma}
\begin{proof}
    We can translate \ref{c8lemma1}-\ref{c8lemma3} and verify over $[0,1]$. Therefore, they follow by Chang's completeness for MV-algebras. \ref{c8lemma4} is proven in \cite{CDM}. 
\end{proof}

\begin{theorem}
    Let $\mathcal{A}=(A,\oplus,\neg,\id,\kappa)$ be an MV-algebra with a unary connective $\kappa$ satisfying $\ref{C7}$. Then $\mathcal{A}$ is a continuous algebra. 
\end{theorem}
\begin{proof}
    We only need to verify \ref{C8}. Let $a=\kappa x$ and $b=\kappa y$. Applying Lemma \ref{c8lemma}, we get
     \begin{align*}
            a&\le a\lor b\\
            \implies a\odot \neg b&\le (a\lor b)\odot\neg b\\
            &=(a\lor b)\odot\neg(b\oplus\neg (b\oplus b))\\
            &=(a\lor b)\odot \neg(\neg b\oplus\neg(\neg b\oplus\neg b))\\
            &=(a\lor b)\odot (b\odot(\neg b\oplus\neg b)).
    \end{align*}
    By Lemma \ref{lemmac7equiv}, $\neg b\oplus \neg b=\neg y$. Thus, 
    \begin{align*}
           a\odot \neg b &\le (a\lor b)\odot (a\lor b)\odot\neg y\\
            &=((a\odot a)\lor (b\odot b))\odot\neg y\\
            &=(x\lor y)\odot\neg y\\
            &=(x\odot \neg y)\lor (y\odot\neg y)\\
            &=x\odot \neg y.            
        \end{align*} 
    Thus, we get $a\odot\neg b\le x\odot\neg y$, which is equivalent to \ref{C8}. Thus, $(A,\oplus, \neg,\id,\kappa)$ is a continuous algebra. 
\end{proof}
\section{Filters}\label{2}
This section introduces the notions of \textit{filters} and \textit{maximal filters} for continuous algebras and characterizes them. The definitions and characterizations are obtained similarly to their MV-algebra counterparts. We use filters and ideals to refer to continuous filters and ideals, respectively.
\begin{definition}[Continuous Ideals]\cite{JK}
    Let $\A=(A,\oplus,\neg,\id,\kappa)$ be a continuous algebra. Then, $I\subseteq A$ is said to be a continuous ideal if $I$ is an ideal of the MV algebra $(A,\oplus,\neg,\id)$, i.e. 
    \begin{enumerate}
        \item $\id\in I$,
        \item $\fall x,y\in I$, $x\oplus y\in I$.
        \item $\fall x\in I, y\in A$ such that $y\le x$, $y\in I$.
    \end{enumerate}
\end{definition}
\begin{definition}[Continuous Filter]\label{defnfilter}
Let $\mathcal{C}=(C,\oplus,\neg,\id,\kappa)$ be a continuous algebra. A set $F\subseteq C$ is said to be a continuous filter of $\mathcal{C}$ if the set $I=\set{\neg a|a\in F}$ is a continuous ideal of $\mathcal{C}$.
\end{definition}

\begin{prop}\label{chrfilter}
    A set $F\subseteq C$ is a filter of $\mathcal{C}=(C,\oplus,\neg,\id,\kappa)$ if and only if the following three conditions are satisfied:
    \begin{enumerate}
        \item $\nid\in F$.
        \item $a,b\in F$ implies $\neg(\neg a\oplus \neg b)\in F$.
        \item $a\in F, b\in C$ such that $a\leq b$ implies $b\in F$.
    \end{enumerate}
\end{prop}
\begin{proof}
Assume that $F$ is a filter.
\begin{itemize}
    \item By Definition~\ref{defnfilter}, $I=\set{\neg a| a\in F}$ is an ideal. In particular, $\id=\neg\nid\in I$. Therefore, $\nid\in F$.
    \item Let $a,b\in F$. By definition, $\neg a,\neg b\in I$. Then, $\neg a\oplus \neg b\in I,$ which implies $\neg(\neg a\oplus \neg b)\in F$.
    \item If $a\in F$ and $b\in C$ such that $a\le b$, then $\neg a\in I$. Also, $a\le b$ implies $$\neg a\oplus b=\nid=\neg \neg b\oplus \neg a,$$ i.e., $\neg b\le \neg a$. Therefore, $\neg b\in I$ and $b\in F$.
\end{itemize}
    Conversely, assume that $F$ satisfies the three conditions above. Let $I=\set{\neg a|a\in F}$.
    \begin{itemize}
        \item $\nid\in F\implies \neg\nid=\id\in I$.
        \item If $a,b\in I$, then $\neg a,\neg b\in F$. So, $\neg(a\oplus b)\in F$, which implies $(a\oplus b)\in I$.
        \item If $a\in I$ and $b\in C$ with $b\le a$, then $\neg a\in F$ and $\neg a\le \neg b$. So, $\neg b\in F$ and $b\in I$.
    \end{itemize}
       Hence, $I$ is a continuous ideal and $F$ is a filter of $\mathcal{C}$.
\end{proof}
\begin{definition}[Maximal filter(/ideal)]
    A proper filter (/ideal) $M$ of a continuous algebra $C$ is said to be a maximal filter (/ideal) if for any filter (/ideal) $M'$ such that $M\subseteq M'$, $M'=M$ or $M'=C$.
\end{definition}
Thus, $M\subseteq C$ is a maximal filter (respectively, ideal) of a continuous algebra if and only if $M$ is a maximal filter(respectively, ideal) of the corresponding MV-algebra.
\begin{prop}\label{p1.2}
     A proper filter $M$ of a continuous algebra $C$ is a maximal filter if and only if $J=\set{\neg a|a\in M}$ is a maximal ideal of $C$.
\end{prop}
\begin{proof}
    Let $M$ be a maximal filter. By definition~\ref{defnfilter}, $J$ is an ideal. Let $J'$ be an ideal containing $J$. If $J\ne J'$, then $M':=\set{\neg a|a\in J'}$ is a filter properly containing $M$. Maximality of $M$ yields $M'=C$. Thus, $J'=C$ and consequently $J$ is a maximal ideal. The converse similarly follows.
\end{proof}
\begin{corol}\label{c:maxfil}
    A proper filter $M$ of a continuous algebra $C$ is a maximal filter if and only if for each $m\in C$, $m\in M$ or $\oplus_n(\neg m)\in M$ for some $n\in\mathbb{N}$; where $\oplus_na$ is defined inductively by $\oplus_0a:=0; \oplus_{n+1}a:=(\oplus_na)\oplus a$.
\end{corol}
\begin{proof}
    \cite[Proposition~1.2.2]{CDM} states that a proper ideal $J$ of an MV-algebra, and consequently of a continuous algebra, is a maximal ideal if and only if for each $a\in C\setminus J$, $\neg \oplus_na\in J$ for some $n\in\mathbb{N}$. Since $b\notin M$ if and only if $\neg b\notin J$ (as $\neg\neg b=b$), we get
    \begin{align*}
        M \text{ is a maximal filter}&\iff J=\set{\neg m|m\in M} \text{ is a maximal ideal}\\
        &\iff a\in C\setminus J \text{ implies } \neg \oplus_n a\in J\text{ for some }n\\
        &\iff b\in C\setminus M \text{ implies } \neg \oplus_n(\neg b)\in J\text{ for some }n\\
        &\iff b\in C\setminus M \text{ implies } \oplus_n(\neg b)\in M\text{ for some }n.
    \end{align*}
\end{proof}
\begin{prop}\label{c2.2}
    Each proper filter is contained in a maximal filter.
\end{prop}
\begin{proof}
    This follows from a routine Zorn's lemma argument.
\end{proof}
\section{Theory}\label{3}
This section defines \textit{theories} and \textit{maximal theories} of Continuous Propositional Logic (CPL) and establishes their correspondence to the filters and maximal filters, respectively, of the corresponding Lindenbaum-type algebras. We also prove a weak deduction theorem for CPL.

\begin{remark}\label{arrowassociates}
    Throughout this paper, $\from$ associates to the left. Moreover, $\neg$ takes precedence over $\from$. Thus, $\neg\alpha\from\beta\from\gamma$ stands for $(\neg\alpha\from\beta)\from \gamma$ and so on.
\end{remark}
\begin{definition}[Theory]\label{defnthoery}
    Let $\mathcal{L}$ be a continuous propositional logic. A non-empty set $T\subseteq \mathcal{L}$ is said to be a theory if whenever $\phi_1,\dots,\phi_n\in T$ and $ \phi\in\mathcal{L}$  satisfy $\vdash \phi\itai\phi_1\itai\phi_2\from\dots\itai\phi_n$, $\phi\in T$.
\end{definition}
\begin{prop}\label{Th=Fil}
    A non-empty set $T\subseteq \mathcal{L}$ is a theory if and only if $[T]:=\set{[\alpha]|\alpha\in T}$ is a filter in $\mathcal{L}/\equiv$.
\end{prop}
\begin{proof}
    Assume that $T$ is a theory.
    \begin{itemize}
        \item Let $\varphi\in T$. $(\top\itai \varphi)\itai \top, \top, \top\itai\varphi$ is a proof for $\top\from\vphi$ from no premises, i.e., $\vdash (\top\itai \varphi)$. Therefore, $\top\in T$, and $[\top]\in [T]$.
        \item Let $[\alpha],[\beta] \in [T]$. Let $v$ be an evaluation function. $$v(\neg(\neg\alpha\itai \beta)\itai\alpha\itai\beta)=\mz{1-\mz{1-v(\alpha)-v(\beta)}-v(\alpha)-v(\beta)}=0.$$
        Thus, $\vDash \neg(\neg\alpha\itai \beta)\itai\alpha\itai\beta$. By the weak completeness theorem for CPL \cite{JK}, we have $ \vdash\neg(\neg\alpha\itai \beta)\itai\alpha\itai\beta$, where $\alpha, \beta\in T$. So, $\neg(\neg\alpha\itai\beta)\in T$, and $\neg(\neg[\alpha]\oplus\neg[\beta])\in [T]$.
        \item Let $\alpha\in T$ and $ \gamma\in \mathcal{L}$ be such that $[\alpha]\le [\gamma]$, then $\neg[\alpha]\oplus[\gamma]=[\gamma]\oplus\neg[\alpha]=\top$. Thus, $\vdash\gamma\itai\alpha$. By definition~\ref{defnthoery}, $\gamma\in T$, and $[\gamma]\in[T]$.
    \end{itemize}   By Proposition~\ref{chrfilter}, $[T]$ is a filter.

    Conversely, assume that $[T]$ is a filter. Let $\alpha_1,\dots,\alpha_n\in T,\alpha\in \mathcal{L}$ such that $\vdash\alpha\itai\alpha_1\itai\alpha_2\from\dots\itai\alpha_n$. Then
    $\top=[\alpha\itai\alpha_1\itai\alpha_2\from\dots\itai\alpha_n]=[\alpha]\oplus\neg[\alpha_1]\oplus\neg[\alpha_2]\dots\oplus\neg[\alpha_n].$
    By the definition of ordering, $$[\alpha]\ge\neg(\neg[\alpha_1]\oplus\neg[\alpha_2]\dots\oplus \neg[\alpha_n]).$$
    Since $[\alpha_1], \dots,[\alpha_n]\in[T]$, by applying condition 2 of Proposition~\ref{chrfilter} inductively, we get $\neg(\neg[\alpha_1]\oplus\neg[\alpha_2]\dots\oplus \neg[\alpha_n])\in [T]$. By condition 3 of Proposition~\ref{chrfilter}, $[\alpha]\in [T]$, which implies $\alpha\in T$. Consequently, $T$ is a theory.
\end{proof}
\begin{prop}\label{th=contains}
    The following are equivalent for any non-empty $T\subseteq \mathcal{L}$:
    \begin{enumerate}
        \item $T$ is a theory.
        \item For each $\vphi\in \mathcal{L}$, $T\vdash\vphi$ implies $\vphi\in T$.
    \end{enumerate}
\end{prop}
\begin{proof}
    Assume $T$ satisfies condition $2$ above. $T$ is non-empty as $T\vdash\top$. Let $\vdash\vphi\itai\vphi_1\itai\vphi_2\from\dots\itai\vphi_n$ for some $\vphi\in\mathcal{L}, \vphi_1,\dots,\vphi_n\in T$. In particular, $T\vdash\vphi\itai\vphi_1\itai\vphi_2\from\dots\itai\vphi_n$ and $T\vdash\vphi_n$. So, $T\vdash\vphi\itai\vphi_1\itai\vphi_2\from\dots\itai\vphi_{n-1}$. Inductively, we get $T\vdash \vphi$. By our assumption, $\vphi\in T$. Therefore, $T$ is a theory.

    Conversely, assume $T$ is a theory. Let $\vphi_1,\dots,\vphi_n$ be a proof of $\vphi$ from $T$. We use strong induction on $n$ to prove $\vphi\in T$. If $n=1$, then $\vphi\in T$ or $\vphi$ is an axiom. If $\vphi\in T$, then the result follows. If $\vphi$ is an axiom, then $\vDash \vphi\from\psi$ for any $\psi\in T$. By the weak completeness theorem, $\vdash \vphi\from \psi$. By the definition of theory, $\vphi\in T$.

    Assume $\alpha\in T$ whenever the proof of $\alpha$ from $T$ has length $<k$. Let $T\vdash\vphi$ such that $\vphi_1,\dots,\vphi_k$ is a proof of $\vphi$ from $T$. If $\vphi\in T$ or is an axiom, then a similar argument to the base case yields the desired result. Otherwise, there exist $i,j<k$ such that $\vphi_i=\vphi\itai\vphi_j$. By the induction hypothesis, $\vphi_i,\vphi_j\in T$. As $\vdash(\vphi\itai\vphi_j)\itai(\vphi\itai\vphi_j)$, $\vdash(\vphi\itai\vphi_j)\itai\vphi_i$. Since $T$ is a theory, $\vphi\in T$.
\end{proof}

\begin{lemma}
    For any evaluation function $v:\mathcal{L}\to[0,1]$ and any natural number $n\ge0$, $v(\beta\itai n\alpha)=\mz{v(\beta)-nv(\alpha)}$, where $\beta\from n\alpha=\beta\underbrace{\itai\alpha\itai\alpha\from\dots\itai\alpha}_{n\text{-times}}$.
\end{lemma}
\begin{proof}
    We prove this by induction on $n$. If $n=0$, then $\beta\itai n\alpha=\beta$. This gives $v(\beta\itai n\alpha)=v(\beta)= \mz{v(\beta)-0v(\alpha)}$. Assume $v(\beta\itai k\alpha)=\mz{v(\beta)-kv(\alpha)}$. Since $\beta\from(k+1)\alpha=(\beta\from k\alpha)\from\alpha,$
    $$v(\beta\itai(k+1)\alpha)=\mz{\mz{v(\beta)-kv(\alpha)}-v(\alpha)} =\mz{v(\beta)-(k+1)v(\alpha)}.$$ So, by induction, the lemma holds.
\end{proof}

\begin{theorem}[Weak deduction theorem]\label{wdt}
    Let $\Gamma\subset\mathcal{L}$, $\alpha,\beta\in \mathcal{L}$. Then, $\Gamma\cup\set{\alpha}\vdash\beta$ if and only if $$\Gamma\vdash\beta \from n\alpha\ \text{for some}\  n\ge0.$$
\end{theorem}
\begin{proof}
    Assume $\Gamma\vdash \beta\itai n\alpha$. In particular, $\Gamma\cup\set{\alpha}\vdash\beta\itai n\alpha$. Moreover, $\Gamma\cup\set{\alpha}\vdash\alpha$ and consequently, $\Gamma\cup\set{\alpha}\vdash\beta$.

    Conversely, let $\Gamma\cup\set{\alpha}\vdash\beta$. Let $\vphi_1,\vphi_2,\dots,\vphi_m$ be a proof of $\beta$ from $\Gamma\cup\set{\alpha}$. We prove $\Gamma\vdash\beta \from n\alpha$ for some $n\ge 0$ by strong induction on $m$. If $m=1$, then $\beta=\vphi_1\in\Gamma\cup\set{\alpha}$ or $\beta$ is an axiom. If $\beta\in \Gamma$ or is an axiom, then $(\beta\itai\alpha)\itai\beta, \beta, \beta\itai\alpha$ is a proof of $\beta\itai\alpha$ from $\Gamma$. So, $\Gamma\vdash\beta\itai\alpha$. Otherwise, $\beta=\alpha,$ in which case $\Gamma\vdash\beta\itai\alpha$ as $\vdash\alpha\itai\alpha$.

    Assume $\Gamma\vdash\xi\from n\alpha$ for some $n$ whenever $\Gamma\cup\set{\alpha}\vdash\xi$ in less than $k$ steps. Let $m=k$. Then, $\beta=\vphi_k$ and $\beta\in \Gamma\cup\set{\alpha}$ or $\beta$ is an axiom or there exist $i,j<k$ such that $\vphi_i=\vphi_k\itai\vphi_j$. If $\beta\in \Gamma\cup\set{\alpha}$ or $\beta$ is an axiom, then the argument from the base case applies. Otherwise, there exist $n_i,n_j\ge0$ such that $\Gamma\vdash\vphi_i\itai n_i\alpha$ and $\Gamma\vdash\vphi_j\itai n_j\alpha$. Let $n_k:=n_i+n_j$. Consider $\xi=((\vphi_k\itai
     n_k\alpha)\itai(\vphi_j\itai n_j\alpha))\itai(\vphi_i\itai n_i\alpha)$. Let $v$ be any evaluation function and let $v(\vphi_i)=a_i, v(\vphi_j)=a_j, v(\vphi_k)=a_k, v(\alpha)=a$.
     \begin{align*}
         &v((\red{(\vphi_k\itai n_k\alpha)} \itai\blue{(\vphi_j\itai n_j\alpha)})\itai\green{(\vphi_i\itai n_i\alpha)})\\
         &=\max\big\{0,\mz{\red{\mz{a_k-n_ka}}-\blue{\mz{a_j-n_ja}}}-\green{\mz{\mz{a_k-a_j}-n_ia}}\big\}.
     \end{align*}

     We show $v(\xi)$ is equal to $0$ by considering the following cases.
     \begin{center}
     \begin{tikzpicture}[node distance=4cm]
     \node(head)[cases]{Cases};
     \node(red0)[left, below=2cm, left of=head]{$a_k\le n_k a$};
     \node(red>0)[left, below=2cm, right of=head]{$a_k>n_ka$};
     \node(blue0)[left, below=2cm, left of=red>0]{$a_j\le n_ja$};
     \node(blue>0)[left, below=2cm, right of=red>0]{$a_j>n_ja$};
     \draw[arrow] (head)-|(red0);
     \draw[arrow] (head)-|(red>0);
     \draw[arrow] (red>0)-|(blue0);
     \draw[arrow] (red>0)-|(blue>0);
     \end{tikzpicture}
     \end{center}
     \begin{enumerate}[label= Case \arabic*., leftmargin=5em]
         \item If $a_k\le n_k a$, then $\red{\mz{a_k-n_ka}}=0$, and hence $\max\{0,\red{\max\{0,}$ $\red{a_k-n_ka\}}-\blue{\mz{a_j-n_ja}}\}=0$. Thus, $\mz{\mz{\red{\mz{a_k-n_ka}}-\blue{\mz{a_j-n_ja}}}-\green{\max\{0,}$ $\green{\mz{a_k-a_j}-n_ia\}}}$ $=0$.
         \item If $a_k>n_k a$, then
         \begin{enumerate}[label*=\arabic*.]
             \item If $a_j\le n_j a$, then $\blue{\mz{a_j-n_ja}}=0$ and $\red{\mz{a_k-n_ka}}=a_k-n_ka>0$. Also, $a_k-a_j>n_ka-n_ja=n_ia\ge0$. Thus, $\green{\mz{\mz{a_k-a_j}-n_ia}}=a_k-a_j-n_ia>0$. This gives $v(\xi)=\mz{a_k-n_ka-a_k+a_j+n_ia}=\mz{a_j-n_ja}=0$.
             \item If $a_j>n_ja$, then $\blue{\mz{a_j-n_ja}}=a_j-n_ja$ and $\red{\mz{a_k-n_ka}}=a_k-n_ka>0$. Also, $$a_k-n_ka-a_j+n_ja=a_k-a_j-n_ia\le\mz{a_k-a_j}-n_ia\le\green{\mz{\mz{a_k-a_j}-n_ia}}.$$ So,
             $v(\xi)=0$.
         \end{enumerate}
     \end{enumerate}
     By the weak completeness theorem, $\vdash \xi$. Since $\Gamma\vdash\vphi_i\itai n_i\alpha$, $\Gamma\vdash\vphi_j\itai n_j\alpha$ and $\Gamma\vdash((\vphi_k\itai
     n_k\alpha)\itai(\vphi_j\itai n_j\alpha))\itai(\vphi_i\itai n_i\alpha)$, we obtain $\Gamma\vdash(\vphi_k\itai n_k\alpha)$. Therefore, by the strong principle of mathematical induction, the weak deduction theorem holds for CPL.
\end{proof}
\begin{definition}[Maximal Theory]
    A theory $T\subseteq \mathcal{L}$ is said to be maximal if $T$ is consistent, i.e., $\bot\notin T$, and for every $\alpha\in \mathcal{L}$, either $\alpha\in T$ or $T\cup\set{\alpha}\vdash\bot$.
\end{definition}
The notion of maximal theory is strictly stronger than that of a theory. For example, the set of all tautologies is a theory which is not maximal. Nevertheless, we can extend a consistent set to a maximal theory.
\begin{theorem}
    Let $S\subseteq \mathcal{L}$ be a consistent set. Then, there exists $T\subseteq \mathcal{L}$ such that $S\subseteq T$ and $T$ is a maximal theory.
\end{theorem}
\begin{proof}
By Proposition~\ref{th=contains}, $\set{\vphi\mid S\vdash\vphi}$ is a consistent theory containing $S$, and the union of a chain of consistent theories containing $S$ is again a consistent theory, since proofs are finite. Hence there is a consistent theory $T\supseteq S$ that is maximal with respect to inclusion. If $\alpha\notin T$, then the theory $\set{\vphi\mid T\cup\set{\alpha}\vdash\vphi}$ properly contains $T$, so it is inconsistent, i.e., $T\cup\set{\alpha}\vdash\bot$. Thus $T$ is a maximal theory.
\end{proof}
\begin{theorem}
    If $T$ is a maximal theory, then $[T]$ is a maximal filter in $\mathcal{L}/\equiv$.
\end{theorem}
\begin{proof}
    By Proposition~\ref{Th=Fil}, $[T]$ is a filter in $\mathcal{L}/\equiv$. It is proper since $\bot\notin T$. Let $[\alpha]\in \mathcal{L}/\equiv$ be such that $[\alpha]\notin [T]$. Since $\alpha\notin T$, $T\cup\set{\alpha}\vdash\bot$. By the weak deduction theorem, $T\vdash \bot\itai n\alpha$ for some $n\ge0$. By Proposition~\ref{th=contains}, $\bot\itai n\alpha\in T$. So, $[\bot\itai n\alpha]=\oplus_n\neg[\alpha]\in[T]$. By Corollary~\ref{c:maxfil}, $[T]$ is a maximal filter.
\end{proof}
\begin{corol}\label{cor:maxth}
    If $T$ is a maximal theory in $\mathcal{L}$, then for each $\alpha\in\mathcal{L}$, $\alpha\in T$ or $\bot\itai n\alpha\in T$ for some $n>0$.
\end{corol}
\begin{proof}
    If $T$ is a maximal theory, then $[T]$ is a maximal filter in $\mathcal{L}/\equiv$. For each $\alpha\in\mathcal{L}$, $[\alpha]\in[T]$ or $\oplus_n \neg[\alpha]\in [T]$. If $[\alpha]\in [T]$, then $\alpha\in T$. Otherwise, $(\dots((\bot\oplus \neg[\alpha])\oplus\neg[\alpha])\dots)\oplus\neg[\alpha]=[\bot\itai\alpha\itai\alpha\from\dots\itai\alpha]\in [T]$. Therefore, $\bot\itai n\alpha\in T$.
\end{proof}
\section{Resolution Sequence}\label{4}
The central idea of this section is to associate with each formula $\vphi$ a sequence of formulae, called its resolution sequence. At each position $n$, the sequence records whether the $n$-th residual of $\vphi$, obtained by successively removing the preceding dyadic contributions, is sufficiently large to cross the corresponding threshold $2^{-n}$, as witnessed by its membership in the maximal theory $T$. Thus, the resolution sequence extracts binary information directly from the algebraic and syntactic structure of the theory. Its significance is that it provides a bridge between the syntactic structure of formulas and their numerical interpretation: the truth value can ultimately be recovered as the sum of the dyadic contributions recorded by the sequence.

Now, we introduce the key tool of this paper. Fixing a theory $T$, a \textit{resolution sequence} for $\alpha$ intends to provide a measure of `syntactic distance' of $\alpha$ from $T$ in binary terms. The motivation for the succeeding definition can be seen as follows.

The binary expansion of $0.625$ can be obtained by firstly comparing it with $0.5$, then comparing $0.625-1\times0.5$ with $0.25$ and finally comparing $0.625-1\times 0.5-0\times 0.25$ with $0.125$. Similarly, we define our sequence by `comparing' each term with negative powers of $2$. This is formalized by:
\begin{definition}\label{def:res}
    Let $T$ be a maximal theory in $\mathcal{L}$ and $\alpha\in \mathcal{L}$. Then, the resolution sequence for $\alpha$ given $T$ is defined by
    $$\alpha_1:=\alpha;\quad \alpha_{i+1}:=\begin{cases}
    \alpha_i\itai 2^{-i} &\text{if }\bot\itai 2^{i}\alpha_i\in T;\\
    \alpha_i& \text{otherwise.}
    \end{cases}$$
    Given a resolution sequence, we use $V_\alpha$ to denote the set $\set{i|\alpha_i\ne\alpha_{i+1}}$.
\end{definition}
We regard $V_\vphi$ as the support of the resolution sequence of $\vphi$, and write $\mathbb{1}_{V\vphi}$ for its characteristic sequence. Thus, its $n$-th digit is $1$ precisely when $n\in V_\vphi$, and is $0$ otherwise. The associated numerical value is encoded by the dyadic sum $\sum_{n\in V_\vphi}2^{-n}$.
Throughout this section, $T$ denotes a fixed maximal theory.
\begin{example}
Consider a maximal theory $T$ containing $p$ and $\vphi=\neg p\from 2^{-2}$. Then, $\vdash (\bot\from 2\vphi)\from 2p$ implies $1\in V_\vphi$ and $\vphi_2=\vphi\from2^{-1}$. Similarly, $\vdash (\bot\from 2^2\vphi_2)\from 4p$ implies $2\in V_\vphi$ and $\vphi_3=\vphi_2\from 2^{-2}\in T$. So, by Proposition~\ref{p4.3} below, $V_\vphi=\set{1,2}$.
\end{example}
\begin{remark}\label{r:equiv}
For any evaluation function $v$ and $b,c_1,\dots,c_k\in[0,1]$, $\mz{\mz{b-c_1}-c_2}=\mz{b-c_1-c_2}$; hence, if $V_\alpha\cap(n-1)=\set{p_1,\dots,p_m}$, then $v(\alpha_n)=\mz{v(\alpha)-\sum_{j=1}^m2^{-p_j}}$. This is used throughout without further mention.

Moreover, if $\beta\from\gamma,\gamma\from\beta\in T$, then $V_\beta=V_\gamma$. Indeed, by induction on $i$, $\beta_i\from\gamma_i$ and $\gamma_i\from\beta_i$ belong to $T$: the formulas $((\bot\from2^i\beta_i)\from(\bot\from 2^i\gamma_i))\from 2^i(\gamma_i\from\beta_i)$ and $((\beta_i\from2^{-i})\from(\gamma_i\from 2^{-i}))\from(\beta_i\from\gamma_i)$ take the value $0$ under every evaluation function, hence are provable by the weak completeness theorem, so $\bot\from 2^i\beta_i\in T$ if and only if $\bot\from2^i\gamma_i\in T$, and the next terms are again equivalent modulo $T$. In particular, $V_\beta=V_\gamma$ whenever $\vdash\beta\from\gamma$ and $\vdash\gamma\from\beta$.
\end{remark}

Our goal is to use the resolution sequence as a syntactic analogue of binary expansions of real numbers. Informally, it measures the `syntactic distance' of $\alpha$ from $T$. The intended interpretation of $V_\alpha$ is the real number whose binary expansion is given by, $\mathbb{1}_{V_\alpha}:\mathbb{N}\to\set{0,1}$, the characteristic function of $V_\alpha$. For example, if $V_\alpha=\set{1,2}$, then the intended interpretation of $V_\alpha$ is $(0.110000\dots)_2=0.75$. Following this interpretation, if $\alpha$ is a member of $T$, then the `syntactic distance' between $\alpha$ and $T$ must be least, and if $\neg \alpha\in T$, then it must be maximum. The propositions $\ref{p4.1}$ and $\ref{p4.2}$ below formalize this.
\begin{prop}\label{p4.1}
    $\alpha\in T$ if and only if $V_\alpha$ is empty.
\end{prop}
\begin{proof}
    Suppose that $\alpha\in T$. Since $T$ is consistent, $\bot\itai 2^{i}\alpha\notin T$ for each $i\ge0$, as otherwise $\bot\in T$. We show by strong induction that $n\notin V_\alpha$ for each $n\in \mathbb{N}$. For $n=1$, we have $\alpha_1=\alpha$ and $\bot\itai2\alpha\notin T$, whence $1\notin V_\alpha$. Assume that $n\notin V_{\alpha}$ for each $n<k$, i.e., $\alpha_{i}=\alpha_{i+1}$ for $i<k$. This gives $\alpha_k=\alpha$. As $\bot\itai 2^{k}\alpha\notin T$, we obtain $k\notin V_{\alpha}$. Hence, $V_{\alpha}$ is empty.

     Conversely, let $\alpha\notin T$. Then $T\cup\set{\alpha}\vdash\bot$, and by the weak deduction theorem $T\vdash \bot\itai n\alpha$ for some $n\in\mathbb{N}$. Choose $m\in \mathbb{N}$ with $2^{m}>n$. By Lemma~\ref{a:p41} in the Appendix, $\vdash (\bot\from 2^m\alpha)\from(\bot\from n\alpha)$. Consequently $T\vdash \bot \itai 2^{m}\alpha$, and $\bot\itai 2^{m}\alpha\in T$ by Proposition~\ref{th=contains}. If $V_\alpha$ were empty, we would have $\alpha_m=\alpha$, hence $\bot\itai2^m\alpha_m\in T$, i.e., $m\in V_\alpha$, a contradiction. Therefore $V_\alpha$ is non-empty.
\end{proof}

\begin{prop}\label{p4.2}
    $\neg\alpha\in T$ if and only if $V_{\alpha}=\mathbb{N}$.
\end{prop}
\begin{proof}
    Suppose that $\neg\alpha\in T$. We prove by induction on $n$ that $n\in V_\alpha$ for each $n\in \mathbb{N}$. If $n=1$, then $\vdash (\bot\itai2\alpha)\itai\neg\alpha$. This can be verified by the weak completeness theorem. Let $v$ be any evaluation function and let $v(\alpha)=a$. Then, $v((\red{\bot\itai2\alpha})\itai \blue{\neg\alpha})=\mz{\red{\mz{1-2a}}-\blue{(1-a)}}=0$, hence the claim. As $\neg\alpha\in T$, by definition of theory, $\bot\from2\alpha\in T$, i.e., $1\in V_\alpha$.
    Assume $n\in V_\alpha$ for $n\le k$ for some $k\in \mathbb{N}$. That is, $\alpha_{n+1}=\alpha_{n}\from2^{-n}$ for each $1\le n\le k$. So, $\alpha_{n+1}=\alpha\from2^{-1}\from2^{-2}\from\dots \from 2^{-n}$ for each $1\le n\le k$. By Lemma~\ref{a:p42a} in the Appendix, $\vdash((\bot\from 2^{k+1}\alpha_{k+1})\from (\bot \from 2^k\alpha_{k}))\from 2^{k+1}\neg\alpha$. Since $\bot \from 2^k\alpha_{k}\in T$ and $\neg\alpha\in T$, we get $\bot\from2^{k+1}\alpha_{k+1}\in T$, i.e., $k+1\in V_{\alpha}$. By strong induction, $V_{\alpha}=\mathbb{N}$.

    Conversely, suppose that $\neg\alpha\notin T$. By Corollary~\ref{cor:maxth}, there exists $m\in\mathbb{N}$ such that $\bot\from m(\neg\alpha)\in T$. Without loss of generality, $m>2$. Then, there exists $k>0$ such that $2^{-k}<1/m$. If $\alpha_{k+1}\ne\alpha\from2^{-1}\from2^{-2}\from\dots\from2^{-k}$, then $V_\alpha\ne \mathbb{N}$. Otherwise, by Lemma~\ref{a:p42b} in the Appendix, $\vdash\neg(\bot\from2^{k+1}\alpha_{k+1})\from2(\bot\from m(\neg \alpha))$.
    So, $\neg(\bot\from2^{k+1}\alpha_{k+1})\in T$. Since $T$ is consistent, $\bot\from2^{k+1}\alpha_{k+1}\notin T$, i.e., $k+1\notin V_\alpha$. Therefore, $V_{\alpha}\ne\mathbb{N}$.
\end{proof}

Proposition \ref{p4.1} above proves that when $\alpha\in T$, the resolution sequence is constant. Preposition \ref{p4.3} generalize this result by showing that if $\alpha_n\in T$, then $\alpha_k=\alpha_n$ for each $k\ge n$.
\begin{prop}\label{p4.3}
    For an $\alpha$, $\alpha_n\in T$ if and only if $k\notin V_\alpha$ for all $k\ge n$.
\end{prop}
\begin{proof}
    A proof similar to that of Proposition~\ref{p4.1} works.
\end{proof}
Any real number $r\in [0,1)$ admits a binary expansion without a tail of $1$-s. Analogously, Preposition \ref{p:unbounded} proves that $\mathbb{1}_{V_\alpha}$ can not have a tail of $1$-s, if $\neg\alpha\notin T$.
\begin{prop}\label{p:unbounded}
    Let $\vphi\in \mathcal{L}$ such that $\neg\vphi\notin T$. Then, $V_\vphi^c$ is unbounded.
\end{prop}
\begin{proof}
    By Proposition~\ref{p4.2}, $V_\vphi\ne\mathbb{N}$, which implies $V_\vphi^c$ is non-empty. Suppose, for contradiction, that $V_{\vphi}^c$ is bounded, and let $n:=\max V_\vphi^c$. As $n\notin V_\vphi$, $\bot\from2^n\vphi_n\notin T$. By Corollary~\ref{cor:maxth}, $\bot\from r(\bot\from 2^n\vphi_n)\in T$ for some integer $r>0$. Choose $k>n$ with $2^{-k+n}<\frac{1}{r}$. Since every integer greater than $n$ lies in $V_\vphi$, we have $\vphi_{k+1}= \vphi_n\from2^{-n-1}\from\dots\from 2^{-k}$. By Lemma~\ref{a:unb} in the Appendix,  $\vdash\red{\neg(\bot\from2^{k+1}\vphi_{k+1})}\from \blue{2(\bot\from r(\bot\from 2^n\vphi_n))}$. Hence $\neg(\bot\from2^{k+1}\vphi_{k+1})\in T$, and by consistency $\bot\from2^{k+1}\vphi_{k+1}\notin T$. So $k+1\notin V_\vphi$ with $k+1>n$, a contradiction. Therefore, $V_{\vphi}^c$ is unbounded.
\end{proof}
\begin{remark}
Proposition \ref{p4.4} and corollary \ref{c4.5} prove that the resolution sequence is compatible with negation. In particular, if $\mathbb{1}_{V_\alpha}$ is the binary expansion of $r$, $\mathbb{1_{V_{\neg\alpha}}}$ is the binary expansion of $1-r$.
\end{remark}
\begin{prop}\label{p4.4}
    Let $\alpha\in \mathcal{L}$ such that $V_\alpha$ is finite with $\max V_\alpha=n$. Then, $V_{\alpha}\cup V_{\neg\alpha}=(n)$ and $V_\alpha\cap V_{\neg\alpha} =\set{n}$; where $(n):=\set{1,2,\dots,n}$.
\end{prop}
\begin{proof}
    We prove by strong induction on $k\le n$ that $k\in V_\alpha\cup V_{\neg\alpha}$, and that $k\in V_\alpha\cap V_{\neg\alpha}$ implies $k=\max V_{\alpha}=\max V_{\neg\alpha}$.

    Let $k=1$. If $\bot\from 2\neg\alpha\in T$, then $k\in V_\alpha\cup V_{\neg\alpha}$. Otherwise, $\bot\from r(\bot\from 2\neg\alpha)\in T$ for some $r>0$. By Lemma~\ref{a:p44a} in the Appendix, $\vdash(\bot\from2\alpha)\from (\bot\from r (\bot\from 2\neg\alpha))$ and hence $\bot\from 2\alpha\in T$. Consequently, $k=1\in V_\alpha\cup V_{\neg\alpha}$. If $1\in V_\alpha\cap V_{\neg\alpha}$, then $\bot\from2\alpha, \bot\from2\neg\alpha\in T$. Consider $\chi=\red{(\alpha\from2^{-1})}\from\blue{(\bot\from2\neg\alpha)}$. Let $v$ be an evaluation function and denote $v(\alpha)$ by $a$. We get $$v(\chi)= \mz{\red{\mz{a-0.5}}-\blue{\mz{1-2(1-a)}}}=\mz{\red{\mz{a-0.5}}-\blue{2\mz{a-0.5}}}=0.$$
    By the weak completeness theorem, $\alpha_2=\alpha\from2^{-1}\in T$. By Proposition~\ref{p4.3}, $1=\max V_\alpha$. Similarly, $(\neg\alpha\from2^{-1})\from(\bot\from2\alpha)$ verifies that $1=\max V_{\neg\alpha}$.

    Assume that the induction hypothesis holds for every  $j\le k-1< n$. Then, $(k-1)=\set{1,2,\dots, k-1}\subseteq V_{\alpha}\cup V_{\neg\alpha}$, and no element of $(k-1)$ belongs to $V_\alpha\cap V_{\neg\alpha}$. If $(k-1)\subseteq V_{\alpha}$ or $(k-1)\subseteq V_{\neg\alpha}$, then the same argument as below (with an empty sum) shows that $k\in V_{\alpha}\cup V_{\neg\alpha}$. Otherwise, let $(k-1)=\set{r_1,\dots,r_p,s_1,\dots, s_q}$ such that $\set{r_1,\dots, r_p}\subseteq V_{\alpha}$ and $\set{s_1,\dots, s_q}\subseteq V_{\neg\alpha}$. 
    So, $\alpha_k=\alpha\from 2^{-r_1}\from 2^{-r_2}\from\dots\from 2^{-r_p}$ and $(\neg\alpha)_k=\neg\alpha\from2^{-s_1}\from2^{-s_2}\from\dots\from 2^{-s_q}$. Also, $\sum_{i\le p}2^{-r_i}+\sum_{j\le q}2^{-s_j}=2^{-1}+2^{-2}+\dots+2^{-k+1}=1-2^{-k+1}$. 
    
    If $\bot\from 2^k\alpha_k\in T$, then $k\in V_\alpha\cup V_{\neg\alpha}$. Otherwise, $\bot\from r(\bot\from 2^k\alpha_k)\in T$ for some $r>0$. By Lemma~\ref{a:p44b} in the Appendix, $\vdash {(\bot\from 2^k(\neg\alpha)_k)}\from{(\bot\from r(\bot\from2^k\alpha_k))}$ and hence $k\in V_{\neg\alpha}\cup V_{\alpha}$.

    Now, let $k\in V_{\alpha}\cap V_{\neg\alpha}$, i.e., $\bot\from 2^k\alpha_k\in T$ and $\bot\from 2^k (\neg\alpha)_k\in T$. By Lemma~\ref{a:p44c} in the Appendix, $\vdash{\alpha_{k+1}}\from({\bot\from 2^k (\neg\alpha)_k})$. So, $\alpha_{k+1}\in T$. Therefore, by Proposition~\ref{p4.3}, $k=\max V_{\alpha}$. Similarly, $(\neg\alpha)_{k+1}\in T$ and $k=\max V_{\neg\alpha}$. This completes the induction.

    It remains to show that $n\in V_{\neg\alpha}$. Apply the above notation with $k=n$, and write $R=\sum_{i\le p}2^{-r_i}$. Since $n=\max V_\alpha$, Proposition~\ref{p4.3} gives $\alpha_{n+1}\in T$. By Lemma~\ref{a:p44d} in the Appendix, $\vdash(\bot\from 2^n(\neg\alpha)_n)\from 2^n\alpha_{n+1}$, and as $\alpha_{n+1}\in T$, we get $\bot\from 2^n(\neg\alpha)_n\in T$, i.e., $n\in V_{\neg\alpha}$. By the induction above, $n=\max V_{\neg\alpha}$. Hence $V_\alpha\cup V_{\neg\alpha}=(n)$ and $V_\alpha\cap V_{\neg\alpha}=\set{n}$.
\end{proof}
\begin{corol}\label{c4.5}
    Let $\alpha \in \mathcal{L}$ such that $V_{\alpha}$ is infinite. Then $V_{\neg\alpha}=\mathbb{N}\setminus V_{\alpha}$.
\end{corol}
\begin{proof}
    If $V_{\alpha}$ is infinite, then $V_{\neg\alpha}$ is also infinite (otherwise $V_\alpha=V_{\neg\neg\alpha}$ would be finite by Proposition~\ref{p4.4}). Also, the induction in the proof of Proposition~\ref{p4.4} shows that $V_{\alpha}\cup V_{\neg\alpha}=\mathbb{N}$. If $k\in V_{\alpha}\cap V_{\neg\alpha}$, the same argument as in proposition \ref{p4.4} shows that $V_\alpha $ and $ V_{\neg\alpha}$ are finite, a contradiction.
\end{proof}

Propositions $\ref{p:half1}$ and $\ref{p:half2}$ prove that the resolution sequence is compatible with the $\half$ connective. In particular, halving a formula corresponds to a right shift in the resolution sequence.
\begin{prop}\label{p:half1}
    Let $\vphi\in \mathcal{L}$. Let $\alpha=\half\vphi$. Then $1\in V_{\alpha}$ if and only if $\neg\vphi\in T$. Additionally, if this condition is satisfied, $V_{\alpha}=\set{1}$.
\end{prop}
\begin{proof}
    Assume that $1\in V_{\alpha}$. That is, $\bot\from 2\alpha\in T$. Consider $\neg\vphi\from(\bot\from2\alpha)$. Let $v$ be any evaluation function and let $v(\alpha)=a$. So, $v(\vphi)=2a$ and $v(\neg\vphi\from(\bot\from2\alpha))=\mz{1-2a-\mz{1-2a}}=0$. By weak completeness theorem, $\vdash \neg\vphi\from(\bot\from2\alpha)$. Thus, $\neg\vphi\in T$.

    Conversely, assume that $\neg\vphi\in T$. Consider $(\bot\from 2\alpha)\from\neg\vphi$. Let $v$ be any evaluation function and let $v(\alpha)=a$. So, $v(\vphi)=2a$ and $v((\bot\from 2\alpha)\from\neg\vphi)=\mz{\mz{1-2a}-(1-2a)}=0$. By weak completeness theorem, $\vdash (\bot\from 2\alpha)\from\neg\vphi$. Thus, $\bot\from2\alpha\in T$, and $1\in V_{\alpha}$.

    Finally, if $\neg\vphi\in T$, then $\alpha_2=\alpha\from 2^{-1}$. Let $v$ be any evaluation function and let $v(\vphi)=x$. $v(\alpha_2)=\mz{2^{-1}x-2^{-1}}=0$. By the weak completeness theorem, $\vdash\alpha_2$ and hence, $\alpha_2\in T$. By Proposition~\ref{p4.3}, $V_{\alpha}=\set{1}$.
\end{proof}
\begin{prop}\label{p:half2}
    Let $\vphi\in \mathcal{L}$ such that $\neg\vphi\notin T$. Let $\alpha=\half\vphi$. Then $n\in V_{\vphi}$ if and only if $n+1\in V_{\alpha}$.
\end{prop}
\begin{proof}
    We prove this using strong induction on $n$. Assume that $1\in V_{\vphi}$, that is, $\bot\from 2\vphi\in T$. As $1\notin V_{\alpha}$ by Proposition~\ref{p:half1}, $\alpha_2=\alpha$. Consider $\red{(\bot\from 2^2\alpha)}\from\blue{(\bot\from2\vphi)}$. Let $v$ be an evaluation function and let $v(\alpha)=a$. So, $v(\vphi)=2a$.  $v(\red{(\bot\from 2^2\alpha)}\from\blue{(\bot\from2\vphi)})=\mz{\red{\mz{1-4a}}-\blue{\mz{1-2\cdot2a}}}=0$. By the weak completeness theorem, $\vdash(\bot\from 2^2\alpha_2)\from(\bot\from2\vphi)$ and hence, $\bot\from 2^2\alpha_2\in T$, i.e., $2\in V_{\alpha}$. Similarly, if $2\in V_{\alpha}$, then $\vdash(\bot\from2\vphi)\from(\bot\from 2^2\alpha_2)$. Thus, $1\in V_{\vphi}$.

    Assume that $n\in V_{\vphi}$ if and only if $n+1\in V_\alpha$ for every $n< k$. Let $\vphi_k=\vphi\from2^{-k_1}\from2^{-k_2}\from
    \dots\from 2^{-k_t}$. By the induction hypothesis, $\alpha_{k+1}=\alpha\from2^{-k_1-1}\from2^{-k_2-1}\from\dots\from 2^{-k_t-1}$. Assume that $k\in V_{\vphi}$. So, $(\bot\from 2^k\vphi_k)\in T$. Consider $\xi=\red{(\bot\from 2^{k+1}\alpha_{k+1})}\from\blue{(\bot\from 2^k\vphi_k)}$. Let $v$ be an evaluation function and let $v(\alpha)=a$ and $v(\vphi)=2a$.
    \begin{align*}
        v(\xi)&=\mz{\red{\mz{1-2^{k+1}v(\alpha_{k+1})}}-\blue{\mz{1-2^kv(\vphi_k)}}}\\
        &=\mz{\red{\mz{1-2^{k+1}\mz{a-\sum_{i\le t}2^{-k_i-1}}}}-\blue{\mz{1-2^k\mz{2a-\sum_{i\le t}2^{-k_i}}}}}\\
        &=0
    \end{align*} 
    By the weak completeness theorem, $\vdash {(\bot\from 2^{k+1}\alpha_{k+1})}\from$ ${(\bot\from 2^k\vphi_k)}$. So, $\bot\from 2^{k+1}\alpha_{k+1}\in T$ and $k+1\in V_{\alpha}$. Similarly, if $k+1\in V_{\alpha}$, then $\vdash (\bot\from 2^k\vphi_k)\from(\bot\from 2^{k+1}\alpha_{k+1})$. Consequently, $k\in V_{\vphi}$. 
\end{proof}

The rest of this section establishes the compatibility of the resolution sequence with $\itai$. A digit-by-digit analysis of truncated subtraction is cumbersome. Unlike negation and halving, truncated subtraction does not induce a simple digitwise transformation of resolution sequences. Rather, the positions where the associated binary sequences of the arguments disagree determine how the subtraction proceeds. Thus, We focus on the positions where the two binary expansions differ and treat the stretches where they agree as blocks. 

If $\neg \vphi\in T$, $\mathbb{1}_{V_{\vphi}}=(1,1,1,\dots)$. Thus, subtraction flips the corresponding digits, the same way negation does. This observation motivates the following proposition

\begin{table}[h]
    \centering
    \begin{tabular}{c|ccccccc}
        $\mathbb{1}_{V_\vphi}$ & 1 & 1 & 1 & 1 & 1 & 1 & \dots\\
        $\mathbb{1}_{V_\psi}$ & 1 & 0 & 1 & 0 & 1 & 0 & \dots \\
        \hline\\
        $\mathbb{1}_{V_{\vphi\from\psi}}$ & 0 & 1 & 0 & 1 & 0 & 1 &\dots 
    \end{tabular}
    \caption{An example motivating Proposition \ref{p:negphi}}
\end{table}

\begin{prop}\label{p:negphi}
    Let $\vphi,\psi,\alpha\in \mathcal{L}$ such that $\alpha=\vphi\from\psi$ and $\neg\vphi\in T$. Then, $V_{\alpha}=V_{\neg\psi}$.
\end{prop}
\begin{proof}
    We use strong induction on $n$ to prove that $n\in V_{\alpha}$ if and only if $n\in V_{\neg\psi}$. For the base case, by Lemma~\ref{a:neg1} in the Appendix, $\vdash(\red{(\bot\from2\alpha)}\from\blue{(\bot\from2(\neg\psi))})\from2\neg\vphi$. So, $\bot\from2(\neg\psi)\in T$ implies $\bot\from 2\alpha \in T$. Conversely, by Lemma~\ref{a:neg2} in the Appendix,  $\vdash(\red{(\bot\from2(\neg\psi))}\from\blue{(\bot\from2\alpha)})\from2\neg\vphi$. So, $(\bot\from 2\alpha)\in T$ implies $\bot\from2(\neg\psi)\in T$. Therefore, $1\in V_\alpha$ if and only if $1\in V_{\neg\psi}$.

    Assume that $i\in V_{\alpha}$ if and only if $i\in V_{\neg\psi}$ for each $i<k$ for some $k\in \mathbb{N}$. Let $V_{\neg\psi}\cap(k-1)=V_{\alpha}\cap(k-1)=\set{p_1,\dots,p_m}$.  By Lemma~\ref{a:neg3} in the Appendix, $\vdash(\red{(\bot\from2^k\alpha_k)}\from\blue{(\bot\from 2^k(\neg\psi)_k)})\from 2^k\neg\vphi$. Thus, $(\red{(\bot\from2^k\alpha_k)}\from\blue{(\bot\from 2^k(\neg\psi)_k)})\in T$.

    Conversely, by Lemma~\ref{a:neg4} in the Appendix, $\vdash(\red{(\bot\from2^k(\neg\psi)_k)}\from\blue{(\bot\from2^k\alpha_k)})\from2^k\neg\vphi$. Then, $(\red{(\bot\from2^k(\neg\psi)_k)}\from$ $\blue{(\bot\from2^k\alpha_k)})\in T$. Therefore, $k\in V_\alpha$ if and only if $k\in V_{\neg\psi}$. Hence, by strong induction, $V_\alpha=V_{\neg\psi}$.
\end{proof}
\begin{prop}\label{p:equal}
    Let $\alpha,\vphi,\psi\in\mathcal{L}$ such that $\alpha=\vphi\from\psi$. If $V_\vphi=V_\psi$, then $V_{\alpha}$ is empty.
\end{prop}
\begin{proof}
    Suppose, towards a contradiction, that $V_{\alpha}$ is non-empty, and let $n=\min V_\alpha$; thus $\alpha_n=\alpha$. Let $V_{\vphi}\cap(n-1)=V_{\psi}\cap (n-1)=\set{n_1,\dots, n_m}$. By Lemma~\ref{a:eq1} in the Appendix,  $\vdash(\red{(\bot\from 2^n\vphi_n)}\from\blue{(\bot\from 2^n\alpha)})\from\green{2^{n-n_m}(\bot\from2^{n_m}\psi_{n_m})}$. Therefore, as $n_m\in V_{\psi}$ and $n\in V_{\alpha}$, we get $n\in V_\vphi=V_{\psi}$. Note that if $n_m$ does not exist, i.e., $V_{\vphi}\cap(n-1)$ is empty, then $\vdash(\bot\from 2^n\vphi)\from (\bot\from 2^n\alpha)$ is easy to verify using the weak completeness theorem. In that case as well, $n\in V_{\alpha}$ implies $n\in V_{\vphi}$.

    Now, By Lemma~\ref{a:eq2} in the Appendix, $\vdash(\red{(\bot\from 2^{n+1}\vphi_{n+1})}\from\blue{2(\bot\from2^{n}\alpha)})\from\green{2(\bot\from2^n\psi_n)}$. So, $n+1\in V_{\vphi}=V_\psi$.

    Let $t$ be the maximum of $V_{\vphi}^c\cap (n)$. Since $t\notin V_{\vphi},\ \bot\from 2^t\vphi_t\notin T$. By Corollary~\ref{cor:maxth}, $\bot\from r(\bot\from 2^t\vphi_t)\in T$ for some $r>0$. By Lemma~\ref{a:eq3} in the Appendix,  $\vdash((\bot\from 2\red{(\bot\from 2^n\alpha)})\from\blue{(\bot\from 2^{n+1}\psi_{n+1})})\from\green{(\bot\from r(\bot\from 2^t\vphi_t))}$. In the case that $t$ does not exist, i.e., $V_{\vphi}\cap (n)=(n)$, $\vdash(\bot\from 2\red{(\bot\from 2^n\alpha)})\from\blue{(\bot\from 2^{n+1}\psi_{n+1})}$ can be easily verified using the weak completeness theorem. Since $\bot\from 2^n\alpha$, $\bot\from 2^{n+1}\psi_{n+1}$ and $\bot\from r(\bot\from 2^t\vphi_t)$ belong to $T$, we obtain $\bot\in T$, which contradicts that $T$ is a consistent theory. Hence, $V_\alpha$ is empty.
\end{proof}

\begin{table}[h]
    \centering
    \begin{tabular}{c|ccccccc}
        $\mathbb{1}_{V_\vphi}$ & 1 & 0 & $\mathbf{0}$ & 0 & 0 & 0 & \dots\\
        $\mathbb{1}_{V_\psi}$ & 1 & 0 & $\mathbf{1}$ & 0 & 1 & 0 & \dots \\
        \hline\\
        $\mathbb{1}_{V_{\vphi\from\psi}}$ & 0 & 0 & 0 & 0 & 0 & 0 &\dots 
    \end{tabular}
    \caption{An example motivating Proposition \ref{p:psiwins}}
\end{table}

\begin{prop}\label{p:psiwins}
    Let $\alpha,\vphi,\psi\in\mathcal{L}$ such that $\alpha=\vphi\from \psi$. If $\min(V_\vphi\Delta V_\psi)\in V_\psi$, then $\alpha\in T$.
\end{prop}
\begin{proof}
    Let $n:=\min (V_{\vphi}\Delta V_\psi)\in V_\psi\setminus V_\vphi$. By Corollary~\ref{cor:maxth}, there exists some $r>0$ such that $\bot\from r(\bot\from2^n \vphi_n)\in T$. Let $V_\vphi\cap (n-1)=V_\psi\cap(n-1)=\set{n_1,\dots n_m}$. By Lemma~\ref{a:psi} in the Appendix, $\vdash(\alpha\from\red{(\bot\from 2^n\psi_n)})\from\blue{(\bot\from r(\bot\from 2^n \vphi_n))}$. Since $\bot\from 2^n\psi_n\in T$ (as $n\in V_\psi$) and $\bot\from r(\bot\from 2^n\vphi_n)\in T$, we get $\alpha\in T$.
\end{proof}
\begin{table}[h]
    \centering
    \begin{tabular}{c|ccccccc}
        $\mathbb{1}_{V_\vphi}$ & 1 & 0 & $\mathbf{1}$ & 0 & 1 & 0 & \dots\\
        $\mathbb{1}_{V_\psi}$ & 1 & 0 & $\mathbf{0}$ & 0 & 0 & 0 & \dots \\
        \hline\\
        $\mathbb{1}_{V_{\vphi\from\psi}}$ & $\mathbf{0}$ & $\mathbf{0}$ & 1 & 0 & 1 & 0 &\dots 
    \end{tabular}
    \caption{An example motivating Proposition \ref{p:below}}
\end{table}

\begin{prop}\label{p:below}
    Let $\vphi,\psi,\alpha\in \mathcal{L}$ such that $\alpha=\vphi\from\psi$ and $\neg\vphi\notin T$. Let $n:=\min (V_\vphi\Delta V_\psi)\in V_\vphi$. Then, $k\notin V_\alpha$ for $k<n$.
\end{prop}
\begin{proof}
    Suppose, towards a contradiction, that $V_\alpha\cap(n-1)\neq\varnothing$ and let $k=\min V_\alpha$. If $k<n-1$, then $V_\vphi$ and $V_\psi$ agree on $(k+1)$, and the argument in the proof of Proposition~\ref{p:equal} (with $k$ in place of $n$) applies verbatim and yields $\bot\in T$, a contradiction. So, it remains to show that $k\neq n-1$. Assume, towards a contradiction, that $k=n-1\in V_\alpha$; thus $\alpha_{n-1}=\alpha$ and $\bot\from 2^{n-1}\alpha\in T$. Note that $\bot\from 2^n\psi_n\notin T$, as $n\notin V_\psi$. By Corollary~\ref{cor:maxth}, there exists some $r>0$ such that $\bot\from r(\bot\from 2^n\psi_n)\in T$. We use induction on $t$ to prove that $t\in V_\vphi$ for each $t\ge n$. The base case is done as $n\in V_\vphi$. Let $p\in V_\vphi$ for each integer $p$ with $n\le p<t$. Let $V_\vphi\cap (k)=V_\psi\cap (k)=\set{n_1,\dots,n_m}$. Consider $$\xi=((\red{(\bot\from 2^t\vphi_t)}\from \blue{2^{t-n_m}(\bot\from 2^{n_m}\psi_{n_m})})\from\green{2^{t-n+1}(\bot\from 2^{n-1}\alpha)})\from(\bot\from r(\bot\from 2^n\psi_n)).$$
    (If $m=0$, the blue term is omitted.) By Lemma~\ref{a:below} in the Appendix,  $\vdash\xi$. Since $\bot\from 2^{n_m}\psi_{n_m}$, $\bot\from 2^{n-1}\alpha$ and $\bot\from r(\bot\from 2^n\psi_n)\in T$, we get $\bot\from 2^t\vphi_t\in T$, i.e., $t\in V_\vphi$. Therefore, by induction, $t\in V_\vphi$ for every $t\ge n$, i.e., $V_{\vphi}^c$ is bounded. This contradicts Proposition~\ref{p:unbounded}, as $\neg\vphi\notin T$. Therefore, $n-1\notin V_\alpha$.
\end{proof}

When studying the difference between two binary sequences, the initial segment where they agree may be ignored. The following preposition formalizes this observation.

\begin{table}[ht]
    \centering
    \begin{minipage}{0.48\textwidth}
        \centering
        \begin{tabular}{c|cccccc}
           $\mathbb{1}_{V_{\vphi}}$&$\mathbf{1}$&$\mathbf{0}$&1&0&1&\dots\\
           $\mathbb{1}_{V_\psi}$&$\mathbf{1}$&$\mathbf{0}$&0&0&0&\dots\\
           \hline\\
           $\mathbb{1}_{V_\alpha}$&0&0&$\mathbf{1}$&$\mathbf{0}$&$\mathbf{1}$&\dots
        \end{tabular}
    \end{minipage}
    \hfill
    \begin{minipage}{0.48\textwidth}
        \centering
        \begin{tabular}{c|cccccc}
            $\mathbb{1}_{V_{\vphi'}}$&${1}$&${0}$&1&0&1&\dots\\
           $\mathbb{1}_{V_{\psi'}}$&$0$&${0}$&0&0&0&\dots\\
           \hline\\
           $\mathbb{1}_{V_{\alpha'}}$&$\mathbf{1}$&$\mathbf{0}$&$\mathbf{1}$&$\mathbf{0}$&$\mathbf{1}$&\dots
        \end{tabular}
    \end{minipage}
\end{table}

\begin{prop}\label{p:shift}
    Let $\vphi,\psi,\alpha\in\mathcal{L}$ such that $\alpha=\vphi\from\psi$ and $\min (V_{\psi}\Delta V_\vphi)>1$. Consider $\vphi'=\neg(\bot\from 2\vphi_2)$, $\psi'=\neg(\bot\from 2\psi_2)$ and $\alpha'=\vphi'\from \psi'$. Then, $V_{\alpha'}=\set{k-1|k\in V_\alpha},\ V_{\vphi'}=\set{k-1|k>1, k\in V_\vphi}$ and $V_{\psi'}=\set{k-1|k>1, k\in V_\psi}$. 
\end{prop}
\begin{proof}
    We apply induction on $k$ to prove $k\in V_{\vphi'}\iff k+1\in V_\vphi$. For $k=1$, consider $\xi=(\bot\from2(\neg(\bot\from2\vphi_2)))\from$ $(\bot\from2^2\vphi_2)$ and $\chi=(\bot\from2^2\vphi_2)\from(\bot\from2(\neg(\bot\from2\vphi_2)))$. By Lemma~\ref{a:shift1} in the Appendix, both of them are provable.
    Therefore, $2\in V_\vphi$ iff $1\in V_{\vphi'}$. Now, fix $k>1$ and suppose that $n\in V_{\vphi'}\iff n+1\in V_\vphi$ for each $n<k$. Let $V_{\vphi}\cap(k)\setminus\set{1}=\set{n_1,\dots,n_m}$. Then, by induction hypothesis, $V_{\vphi'}\cap(k-1)=\set{n_1-1,\dots,n_m-1}$. 
    \begin{enumerate}[label=Case \arabic*.]
        \item If $1\in V_\vphi$, consider $\xi=(\bot\from2^k(\neg(\bot\from2\vphi_2))_k)\from(\bot\from 2^{k+1}\vphi_{k+1})$ and $\chi=(\bot\from 2^{k+1}\vphi_{k+1})\from(\bot\from2^k(\neg(\bot\from2\vphi_2))_k)$. By Lemma~\ref{a:shift2}(1) in the Appendix, both take the value $0$ under every evaluation function. Therefore,  $k\in V_{\vphi'}\iff k+1\in V_\vphi$.
        \item If $1\notin V_\vphi$, then, by Corollary~\ref{cor:maxth}, there exists $r>0$ such that $\bot\from r(\bot\from 2\vphi)\in T$. Consider $$\xi=((\bot\from2^k(\neg(\bot\from2\vphi_2))_k)\from(\bot\from 2^{k+1}\vphi_{k+1}))\from (\bot\from r(\bot\from 2\vphi)).$$ By Lemma~\ref{a:shift2}(2) in the Appendix, $v(\xi)=0$ for every evaluation function $v$. Similarly, the converse also follows.  
    \end{enumerate}
    Therefore, $k\in V_{\vphi'}\iff k+1\in V_\vphi$.

    Finally, we use induction on $k$ to prove $k\in V_{\alpha'}\iff k+1\in V_\alpha$. For $k=1$, 
    \begin{enumerate}[label=Case \arabic*.]
        \item If $1\notin V_\vphi$ (equivalently, $1\notin V_\psi$), then, by Corollary~\ref{cor:maxth}, there exist $r,s>0$ such that $\bot\from r(\bot\from 2\vphi), \bot\from s(\bot\from 2\psi)\in T$. Consider $\xi=(\bot\from 2\alpha')\from(\bot\from2^2\alpha)\from (\bot\from r(\bot\from2\vphi))\from(\bot\from s(\bot\from 2\psi))$ and, for the converse, $\chi=(\bot\from2^2\alpha)\from(\bot\from 2\alpha')\from (\bot\from r(\bot\from2\vphi))\from(\bot\from s(\bot\from 2\psi))$. By Lemma~\ref{a:shift3}(1) in the Appendix, both take the value $0$ under every evaluation function.
        \item If $1\in V_\vphi\cap V_\psi$, consider $\xi=(\bot\from 2\alpha')\from(\bot\from2^2\alpha)\from 2(\bot\from 2\vphi)\from 2(\bot\from 2\psi)$ and, for the converse, $\chi=(\bot\from 2^2\alpha)\from(\bot\from2\alpha')\from 2(\bot\from 2\vphi)\from 2(\bot\from 2\psi)$. By Lemma~\ref{a:shift3}(2) in the Appendix, both take the value $0$ under every evaluation function.
    \end{enumerate}
    Therefore, $1\in V_{\alpha'}\iff 2\in V_\alpha$.
    
    Now, fix $k>1$ and suppose that $n\in V_{\alpha'}\iff n+1\in V_\alpha$ for each $n<k$. Let $V_\alpha\cap (k)=\set{n_1,\dots,n_m}$. 
    \begin{enumerate}[label=Case \arabic*.]
        \item If $1\notin V_\vphi$ (equivalently, $1\notin V_\psi$), then, by Corollary~\ref{cor:maxth}, there exist $r,s>0$ such that $\bot\from r(\bot\from 2\vphi), \bot\from s(\bot\from 2\psi)\in T$. Consider $\xi=(\bot\from 2^k\alpha'_k)\from(\bot\from2^{k+1}\alpha_{k+1})\from (\bot\from r(\bot\from2\vphi))\from(\bot\from s(\bot\from 2\psi))$. By Lemma~\ref{a:shift4}(1) in the Appendix, $v(\xi)=0$ for every evaluation function $v$. The converse follows similarly. 
        \item If $1\in V_\vphi\cap V_\psi$, consider $\xi=(\bot\from 2^k\alpha'_k)\from(\bot\from2^{k+1}\alpha_{k+1})\from 2^k(\bot\from 2\vphi)\from 2^k(\bot\from 2\psi)$ and, for the converse, $\chi=(\bot\from 2^{k+1}\alpha_{k+1})\from(\bot\from2^k\alpha'_k)\from 2^k(\bot\from 2\vphi)\from 2^k(\bot\from 2\psi)$. By Lemma~\ref{a:shift4}(2) in the Appendix, both take the value $0$ under every evaluation function.
    \end{enumerate}
    Therefore, $k\in V_{\alpha'}\iff k+1\in V_\alpha$. 
\end{proof}
For $\vphi\in\mathcal{L}$, call $\vphi'=\neg(\bot\from2\vphi_2)$ the \emph{shift} of $\vphi$ by $1$, and denote it by $S_1\vphi$. The shift of $\vphi$ by $n$ is defined inductively by $S_n\vphi=S_1S_{n-1}\vphi$. By Proposition~\ref{p:shift} (whose assertion on $V_{\vphi'}$ does not depend on $\psi$) and induction on $n$, $V_{S_n\vphi}=\set{k-n\mid k\in V_\vphi, k>n}$. In view of Proposition \ref{p:shift}, we shall henceforth restrict our attention to the pair of binary sequences that disagree at the first position.
\begin{prop}\label{p:1in}
    Let $\vphi,\psi,\alpha\in\mathcal{L}$ such that $\alpha=\vphi\from\psi$ and $1=\min (V_\vphi\Delta V_\psi)\in V_\vphi$. If $m=\min ((V_\vphi\Delta V_\psi)\setminus\set{1})\in V_\vphi$, then $1\in V_\alpha$.  
\end{prop}
\begin{proof}
    Since $m\notin V_\psi$, by Corollary~\ref{cor:maxth}, there exists $r>0$ such that $\bot\from r(\bot\from 2^m\psi_m)\in T$. Let $V_\psi\cap(m)=\set{n_1,\dots, n_k}$. Thus, $V_\vphi\cap(m)=\set{1,n_1,\dots, n_k,m}$. Consider $\xi=((\bot\from 2\alpha)\from (\bot\from 2^m\vphi_m))\from(\bot\from r(\bot\from 2^m\psi_m))$. By Lemma~\ref{a:1in} in the Appendix, $\vdash\xi$, and since $\bot\from 2^m\vphi_m$ and $\bot\from r(\bot\from 2^m\psi_m)$ belong to $T$, $\bot\from 2\alpha\in T$.
    Thus, $1\in V_\alpha$.
\end{proof}
\begin{prop}\label{p:1inred}
    Let $\vphi,\psi,\alpha\in\mathcal{L}$ such that $\alpha=\vphi\from\psi$ and $1=\min V_\vphi\Delta V_\psi\in V_\vphi, \neg\vphi\notin T$. Let $m=\min ((V_\vphi\Delta V_\psi)\setminus\set{1})\in V_\vphi$. If $\alpha'=S_1(\vphi\from2^{-1})\from S_1\psi$, then $V_{\alpha'}=\set{k>0|k+1\in V_\alpha}$.
\end{prop}
\begin{proof}
    We first claim that if $\chi\in\mathcal{L}$ is such that $\neg\chi\notin T$ and $1\in V_\chi$, then $V_{\chi\from2^{-1}}=V_\chi\setminus\set{1}$. Since $\neg\chi\notin T$, by Proposition~\ref{p4.2}, there exists $k\notin V_\chi$. Let $m$ be the minimum such $k$ (in this paragraph only). Then $m\ge 2$ and, by Corollary~\ref{cor:maxth}, there exists $r>0$ such that $\bot\from r(\bot\from 2^m\chi_m)\in T$. Consider $\xi=(\bot\from2^{m-1}(\bot\from 2(\chi\from2^{-1})))\from (\bot\from r(\bot\from 2^m\chi_m))$. By Lemma~\ref{a:1inred} in the Appendix, $\vdash\xi$, so $\bot\from2^{m-1}(\bot\from 2(\chi\from2^{-1}))\in T$. As $T$ is consistent, $\bot\from 2(\chi\from2^{-1})\notin T$. Therefore, $1\notin V_{\chi\from2^{-1}}$. Hence $(\chi\from2^{-1})_2=\chi\from2^{-1}=\chi_2$, and for $n>1$, $n\in V_{\chi\from2^{-1}}\iff n\in V_\chi$. This proves the claim.

    By the claim, $V_{\vphi\from2^{-1}}=V_\vphi\setminus\set{1}$, so $\min V_{\vphi\from2^{-1}}\Delta V_\psi=m>1$. By Proposition~\ref{p:shift} applied to $\vphi\from2^{-1}$ and $\psi$, $V_{\alpha'}=\set{k-1|k\in V_{(\vphi\from2^{-1})\from\psi}}$. Now, $(\vphi\from2^{-1})\from\psi$ and $\alpha\from2^{-1}$ take the same value $\mz{v(\vphi)-v(\psi)-2^{-1}}$ under every evaluation function $v$, so they are provably equivalent by the weak completeness theorem, and $V_{(\vphi\from2^{-1})\from\psi}=V_{\alpha\from2^{-1}}$ by Remark~\ref{r:equiv}. Finally, $\vdash \neg\vphi\from\neg\alpha$ (its value is $\mz{\mz{v(\vphi)-v(\psi)}-v(\vphi)}=0$), so $\neg\alpha\notin T$, and $1\in V_\alpha$ by Proposition~\ref{p:1in}. By the claim, $V_{\alpha\from2^{-1}}=V_\alpha\setminus\set{1}$. Hence, $V_{\alpha'}=\set{k>0|k+1\in V_\alpha}$.
\end{proof}
\begin{prop}\label{p:1out}
    Let $\vphi,\psi,\alpha\in\mathcal{L}$ such that $\alpha=\vphi\from\psi$ and $1=\min V_\vphi\Delta V_\psi\in V_\vphi$. If $n=\min ((V_\vphi\Delta V_\psi)\setminus\set{1})\in V_\psi$, then $1\notin V_\alpha$.
\end{prop}
\begin{proof}
    Let $V_\psi\cap(n-1)=\set{n_1,\dots,n_m}$. Note that $\neg\vphi\notin T$, since otherwise $V_\vphi=\mathbb{N}$ by Proposition~\ref{p4.2}, contradicting $n\notin V_\vphi$. So, by Proposition~\ref{p:unbounded}, $V_\vphi^c$ is unbounded. Let $k=\min V_{\vphi}^c\setminus(n)$. Then, $k\notin V_\vphi$ and hence, by Corollary~\ref{cor:maxth}, there exists $r>0$ such that $\bot\from r(\bot\from 2^k\vphi_k)\in T$. Consider $\xi=\bot\from2^{k-1}(\bot\from 2\alpha)\from2^{k-n}(\bot\from 2^n\psi_n)\from(\bot\from r(\bot\from 2^k\vphi_k))$. By Lemma~\ref{a:1out} in the Appendix, $\vdash\xi$. Since $\bot\from 2^n\psi_n\in T$ (as $n\in V_\psi$) and $\bot\from r(\bot\from 2^k\vphi_k)\in T$, we get $\bot\from2^{k-1}(\bot\from 2\alpha)\in T$. As $T$ is consistent, $\bot\from 2\alpha\notin T$. Thus, $1\notin V_\alpha$.
\end{proof}
\begin{prop}\label{p:mid}
    Let $\vphi,\psi,\alpha\in\mathcal{L}$ such that $\alpha=\vphi\from\psi$ and $1=\min V_\vphi\Delta V_\psi\in V_\vphi$. If $n=\min ((V_\vphi\Delta V_\psi)\setminus\set{1})\in V_\psi$, then $k\in V_\alpha$ for $1<k<n$.
\end{prop}
\begin{proof}
    Let $V_\psi\cap(n-1)=\set{n_1,\dots, n_m}$; thus $V_\vphi\cap(n-1)=\set{1,n_1,\dots,n_m}$. If $m=0$, we put $n_m=1$ (so that $\vphi_{n_m}=\vphi$). Since $1\notin V_\psi$, $\neg\psi\notin T$ by Proposition~\ref{p4.2}, so $V_\psi^c$ is unbounded by Proposition~\ref{p:unbounded}. Let $t=\min V_\psi^c\setminus (n)$. By Corollary~\ref{cor:maxth}, there exists $r>0$ such that $\bot\from r(\bot\from 2^t\psi_t)\in T$. We use induction on $k$; by Proposition~\ref{p:1out} and the induction hypothesis, $\alpha_k=\alpha\from2^{-2}\from 2^{-3}\dots \from 2^{-k+1}$. Consider $\xi=(\bot\from 2^k\alpha_k)\from 2^{k-n_m}(\bot\from 2^{n_m}\vphi_{n_m})\from(\bot\from r(\bot\from 2^t\psi_t))$. Note that if $k< n_m$ then $2^{k-n_{m}}(\bot\from 2^{n_m}\vphi_{n_m})$ is not a well formed formula. In that case, we replace it with $(\bot\from2^{n_m}\vphi_{n_m})$; this only decreases the value of $v(\xi)$, and the calculations in Lemma~\ref{a:mid} reach the same conclusion. By Lemma~\ref{a:mid} in the Appendix, $\vdash\xi$. Since $\bot\from 2^{n_m}\vphi_{n_m}$ and $\bot\from r(\bot\from 2^t\psi_t)$ belong to $T$, we get $\bot\from 2^k(\alpha\from2^{-2}\from 2^{-3}\dots \from 2^{-k+1})\in T$, i.e., $k\in V_\alpha$. This proves the result inductively.
\end{proof}
\begin{prop}\label{p:nout}
    Let $\vphi,\psi,\alpha\in \mathcal{L}$ such that $\alpha=\vphi\from\psi$ and $1=\min V_\vphi\Delta V_\psi\in V_\vphi, n=\min (V_\vphi\Delta V_\psi)\setminus\set{1}\in V_\psi$ and $t=\min (V_\vphi\Delta V_\psi)\setminus\set{1,n}\in V_\psi$. Then, $n\notin V_\alpha$.
\end{prop}
\begin{proof}
        Let $V_\psi\cap(t-1)=\set{n,n_1,\dots, n_m}$. As in the proof of Proposition~\ref{p:1out}, $\neg\vphi\notin T$, so $V_\vphi^c$ is unbounded. Let $k=\min V_\vphi^c\setminus (t)$. By Corollary~\ref{cor:maxth}, there exists $r>0$ such that $\bot\from r(\bot\from 2^k\vphi_k)\in T$. By Propositions~\ref{p:1out} and~\ref{p:mid}, $\alpha_n=\alpha\from2^{-2}\from\dots\from 2^{-n+1}$. Consider $\xi=\bot\from 2^{k-n}(\bot\from 2^n\alpha_n)\from2^{k-t}(\bot\from2^t\psi_t)\from(\bot\from r(\bot\from 2^k\vphi_k))$. By Lemma~\ref{a:nout} in the Appendix, $\vdash\xi$. Since $\bot\from 2^t\psi_t$ and $\bot\from r(\bot\from 2^k\vphi_k)$ belong to $T$, we get $\bot\from 2^{k-n}(\bot\from 2^n\alpha_n)\in T$; as $T$ is consistent, $\bot\from 2^n\alpha_n\notin T$. Thus, $n\notin V_\alpha$.
\end{proof}
\begin{prop}\label{p:nin}
    Let $\vphi,\psi,\alpha\in \mathcal{L}$ such that $\alpha=\vphi\from\psi$ and $1=\min V_\vphi\Delta V_\psi\in V_\vphi, n=\min (V_\vphi\Delta V_\psi)\setminus\set{1}\in V_\psi$ and $t=\min (V_\vphi\Delta V_\psi)\setminus\set{1,n}\in V_\vphi$. Then, $n\in V_\alpha$.
\end{prop}
\begin{proof}
    Let $V_\psi\cap(t-1)=\set{n,n_1,\dots, n_m}$. Since $t\notin V_\psi$, by Corollary~\ref{cor:maxth}, there exists $r>0$ such that $\bot\from r(\bot\from 2^t\psi_t)\in T$. By Propositions~\ref{p:1out} and~\ref{p:mid}, $\alpha_n=\alpha\from2^{-2}\from\dots\from 2^{-n+1}$. Consider $\xi=(\bot\from2^n\alpha_n)\from(\bot\from2^t\vphi_t)\from$ $(\bot\from r(\bot\from 2^t\psi_t))$. By Lemma~\ref{a:nin} in the Appendix, $v(\xi)=0$  $\vdash\xi$. Since $\bot\from 2^t\vphi_t$ and $\bot\from r(\bot\from 2^t\psi_t)$ belong to $T$, we get $\bot\from2^n\alpha_n\in T$. Thus, $n\in V_\alpha$.
\end{proof}
\begin{prop}\label{p:nin2}
    Let $\vphi,\psi,\alpha\in \mathcal{L}$ such that $\alpha=\vphi\from\psi$ and $V_\vphi\Delta V_\psi=\set{1,n}$ with $1\in V_\vphi$ and $n\in V_\psi$. Then, $n\in V_\alpha$.
\end{prop}
\begin{proof}
    By Propositions~\ref{p:1out} and~\ref{p:mid}, $\alpha_n=\alpha\from2^{-2}\from\dots\from 2^{-n+1}$. Suppose that $n\notin V_\alpha$. By Corollary~\ref{cor:maxth}, there exists $s>0$ such that $\bot\from s(\bot\from 2^n\alpha_n)\in T$. Since $1\notin V_\psi$, $\neg\psi\notin T$ by Proposition~\ref{p4.2}, and $V_\psi^c$ is unbounded by Proposition~\ref{p:unbounded}. Choose $k\notin V_\psi$ such that $k>n$ and $2^{k-n}\ge s$. Then $k\notin V_\vphi$, and by Corollary~\ref{cor:maxth}, there exists $r>0$ such that $\bot\from r(\bot\from 2^k\psi_k)\in T$. Let $V_\psi\cap(k-1)=\set{n,n_1,\dots,n_m}$, so that $V_\vphi\cap(k-1)=\set{1,n_1,\dots,n_m}$, and let $j=\max V_\vphi\cap(k-1)$; then $\bot\from 2^j\vphi_j\in T$. Consider $$\xi=\bot\from 2^kr(\bot\from2^j\vphi_j)\from 2^kr(\bot\from r(\bot\from 2^k\psi_k))\from 2^kr(\bot\from s(\bot\from 2^n\alpha_n)).$$ By Lemma~\ref{a:nin2} in the Appendix, $\vdash\xi$. Since $\bot\from2^j\vphi_j$, $\bot\from r(\bot\from 2^k\psi_k)$ and $\bot\from s(\bot\from 2^n\alpha_n)$ belong to $T$, we get $\bot\in T$, a contradiction. Thus, $n\in V_\alpha$.
\end{proof}
\begin{prop}\label{p:redphi}
    Let $\vphi,\psi,\alpha\in\mathcal{L}$ such that $\alpha=\vphi\from\psi$. Let $1=\min V_\vphi\Delta V_\psi\in V_\vphi$, $n=\min (V_\vphi\Delta V_\psi)\setminus\set{1}\in V_\psi$ and either $t=\min (V_{\vphi}\Delta V_\psi)\setminus\set{1,n}\in V_\vphi$ or $V_\vphi\Delta V_\psi=\set{1,n}$. If $\alpha'=S_n\vphi\from S_n\psi$, then $k\in V_{\alpha'}$ if and only if $n+k\in V_\alpha$.
\end{prop}
\begin{proof}
    First, we use induction on $k$ to prove that $S_k\vphi$ and $\neg(\bot\from 2^k\vphi_{k+1})$ are provably equivalent; by Remark~\ref{r:equiv}, we may then replace one by the other. It is true for $k=1$ by definition. Let it be true for $k$. By Lemma~\ref{a:redphi1} in the Appendix, the claim holds for $k+1$. Thus, $S_n\vphi$ is provably equivalent to $\neg(\bot\from 2^n\vphi_{n+1})$, and similarly $S_n\psi$ is provably equivalent to $\neg(\bot\from 2^{n}\psi_{n+1})$.

    Let $V_\psi\cap (n-1)=\set{n_1,n_2,\dots, n_m}$. By Propositions~\ref{p:1out}, \ref{p:mid} and~\ref{p:nin} (respectively~\ref{p:nin2}), $1\notin V_\alpha$ and $2,\dots,n\in V_\alpha$. Since $n\notin V_\vphi$, by Corollary~\ref{cor:maxth}, there exists $r>0$ such that $\bot\from r(\bot\from 2^n\vphi_n)\in T$. Now, we use induction on $k$ to prove $k\in V_{\alpha'}$ if and only if $n+k\in V_\alpha$. Let $j\in V_{\alpha'}$ if and only if $n+j\in V_\alpha$ for $j<k$ for a fixed $k\ge1$, and let $V_{\alpha'}\cap(k-1)=\set{u_1,\dots, u_l}$ ($l=0$ if $k=1$). Then, $\alpha_{n+k}=\alpha\from 2^{-2}\from\dots\from2^{-n}\from 2^{-n-u_1}\from\dots\from 2^{-n-u_l}$. Consider
    \begin{align*}
        \xi&=(\bot\from 2^k\alpha'_k)\from (\bot\from 2^{n+k}\alpha_{n+k})\from 2^k(\bot\from 2^n\psi_n)\from(\bot\from r(\bot\from 2^n\vphi_n)),\\
        \chi&=(\bot\from 2^{n+k}\alpha_{n+k})\from (\bot\from 2^k\alpha'_k)\from(\bot\from r(\bot\from 2^n\vphi_n)).
    \end{align*}
    By Lemma~\ref{a:redphi2} in the Appendix, $v(\xi)=v(\chi)=0$ for every evaluation function $v$.

    By the weak completeness theorem, $\vdash\xi$ and $\vdash\chi$. Since $\bot\from 2^n\psi_n\in T$ (as $n\in V_\psi$) and $\bot\from r(\bot\from 2^n\vphi_n)\in T$, $\xi$ shows that $n+k\in V_\alpha$ implies $k\in V_{\alpha'}$, and $\chi$ shows the converse. Thus, $k\in V_{\alpha'}$ if and only if $n+k\in V_\alpha$.
\end{proof}
\begin{prop}\label{p:redpsi}
    Let $\vphi,\psi,\alpha\in\mathcal{L}$ such that $\alpha=\vphi\from\psi$. Let $1=\min V_\vphi\Delta V_\psi\in V_\vphi$, $n=\min (V_\vphi\Delta V_\psi)\setminus\set{1}\in V_\psi$ and $t=\min (V_{\vphi}\Delta V_\psi)\setminus\set{1,n}\in V_\psi$. If $\alpha'=\neg\half\neg S_n\vphi\from \half S_n\psi$, then $k\in V_{\alpha'}$ if and only if $n+k-1\in V_\alpha$.
\end{prop}
\begin{proof}
    We will use induction on $k$ to prove that $k\in V_{\alpha'}$ if and only if $n+k-1\in V_\alpha$. By Propositions~\ref{p4.4}, \ref{c4.5}, \ref{p:half1}, \ref{p:half2} and the remark following Proposition~\ref{p:shift}, we know that $1\in V_{\neg\frac{1}{2}\neg S_n\vphi}\setminus V_{\frac{1}{2}S_n \psi}$ and $\min (V_{\neg\frac{1}{2}\neg S_n\vphi}\Delta V_{\frac{1}{2}S_n\psi})\setminus \set{1}\in V_{\frac{1}{2}S_n\psi}$. Thus, $1\notin V_{\alpha'}$ by Proposition~\ref{p:1out} and $n=n+1-1\notin V_\alpha$ by Proposition~\ref{p:nout}. This proves the base case of induction. Let $j\in V_{\alpha'}$ if and only if $n+j-1\in V_\alpha$ for $j<k$ for a fixed $k>1$. Let $V_{\alpha'}\cap (k-1)=\set{u_1,\dots, u_l}$ and $V_\vphi\cap (n)=\set{1,n_1,\dots, n_m}$; here $n_m$ denotes the largest element of $V_\vphi\cap(n-1)$ ($n_m=1$ if $m=0$). Let $w=\max V_\psi^c\cap(n)$, which exists as $1\notin V_\psi$. By Corollary~\ref{cor:maxth}, there exist $r,s>0$ such that $\bot\from r(\bot\from 2^n\vphi_n)\in T$ and $\bot\from s(\bot\from 2^w\psi_w)\in T$. By Propositions~\ref{p:1out}, \ref{p:mid}, \ref{p:nout} and the induction hypothesis, $\alpha_{n+k-1}=\alpha\from2^{-2}\from\dots\from 2^{-n+1}\from 2^{-n-u_1+1}\from\dots\from 2^{-n-u_l+1}$. Consider
    \begin{align*}
        \xi&=(\bot\from 2^{k}\alpha'_k)\from(\bot\from 2^{n+k-1}\alpha_{n+k-1})\from 2^{k-1}(\bot\from 2^n\psi_n)\from (\bot\from r(\bot\from 2^n\vphi_n)),\\
        \chi&=(\bot\from 2^{n+k-1}\alpha_{n+k-1})\from(\bot\from 2^k\alpha_{k}')\from2^{n+k-1-n_m}(\bot\from 2^{n_m}\vphi_{n_m})\from2^{k-1}(\bot\from 2^n\psi_n)\\
        &\from(\bot\from r(\bot\from 2^n\vphi_n))\from(\bot\from s(\bot\from 2^{w}\psi_{w})).
    \end{align*}
    By Lemma~\ref{a:redpsi} in the Appendix, $v(\xi)=v(\chi)=0$ for every evaluation function $v$.

    By the weak completeness theorem, $\vdash\xi$ and $\vdash\chi$. Since $\bot\from 2^n\psi_n$, $\bot\from 2^{n_m}\vphi_{n_m}$, $\bot\from r(\bot\from 2^n\vphi_n)$ and $\bot\from s(\bot\from 2^{w}\psi_{w})$ belong to $T$, $\xi$ shows that $n+k-1\in V_\alpha$ implies $k\in V_{\alpha'}$, and $\chi$ shows the converse. Thus, $k\in V_{\alpha'}$ if and only if $k+n-1\in V_\alpha$.
\end{proof}
\begin{prop}\label{p:only1}
    Let $\vphi,\psi,\alpha\in\mathcal{L}$ such that $\alpha=\vphi\from\psi$. If $V_\vphi\Delta V_\psi=\set{1}$ and $1\in V_\vphi$, then $V_\alpha=\set{1}$.
\end{prop}
\begin{proof}
    Note that $\neg\vphi\notin T$: otherwise $V_\vphi=\mathbb{N}$ and $V_\psi=\mathbb{N}\setminus\set{1}$, so $V_\psi^c$ is bounded, and $\neg\psi\in T$ by Proposition~\ref{p:unbounded}, i.e., $V_\psi=\mathbb{N}$, a contradiction.

    If $V_\alpha$ is empty, then $\alpha\in T$. Consider $\xi=(\bot\from 2\psi)\from(\bot\from 2\vphi)\from2\alpha$. By Lemma~\ref{a:only1a} in the Appendix, $v(\xi)=0$ for every evaluation function $v$. Thus, $1\in V_\vphi$ implies $1\in V_\psi$ which contradicts $V_\vphi\Delta V_\psi=\set{1}$.

    Now, if $1\notin V_\alpha$, we will use induction to show that $k\in V_\alpha$ for $k\ge 2$. If $V_\psi$ is empty, then $\psi\in T$. Then, $\alpha\from \vphi$ is provable and $\vphi\from\alpha\from \psi$ is provable, so $\alpha\from\vphi,\vphi\from\alpha\in T$. Thus, $V_\alpha=V_\vphi=\set{1}$ by Remark~\ref{r:equiv}. So, assume otherwise. Let $2\le t=\min V_\psi$; then $t\in V_\vphi$, $\vphi_t=\vphi_2$ and $\psi_{t-1}=\psi$. By Corollary~\ref{cor:maxth}, there exists $r>0$ such that $\bot\from r(\bot\from 2^{t-1}\psi)\in T$. Let $j\in V_\alpha$ for $2\le j<k$, so that $\alpha_k=\alpha\from 2^{-2}\from\dots\from 2^{-k+1}$.

    If $k\le t$, consider $\xi=(\bot\from 2^k\alpha_k)\from(\bot\from 2^t\vphi_2)\from(\bot\from r(\bot\from 2^{t-1}\psi))$. By Lemma~\ref{a:only1b} in the Appendix, $v(\xi)=0$ for every evaluation function $v$.

    If $k>t$, let $w=\min V_\psi^c\setminus(k)$ (it exists by Proposition~\ref{p:unbounded}, as $1\notin V_\psi$). Let $V_\psi\cap (w)=\set{n_1,\dots,n_m}$; thus $V_\vphi\cap(w)=\set{1,n_1,\dots,n_m}$. Consider $\xi=(\bot\from 2^k\alpha_k)\from 2^{k-n_m}(\bot\from 2^{n_m}\vphi_{n_m})\from (\bot\from r(\bot\from 2^w\psi_w))$, where $\bot\from r(\bot\from 2^w\psi_w)\in T$. Note that if $n_m>k$, then $2^{k-n_m}(\bot\from 2^{n_m}\vphi_{n_m})$ is not well defined. In that case, replace $2^{k-n_m}$ by $1$; this only decreases the value of $v(\xi)$. By Lemma~\ref{a:only1c} in the Appendix, $v(\xi)=0$ for every evaluation function $v$.

    In both cases, by the weak completeness theorem, $\vdash\xi$, and as the other subtracted formulas belong to $T$, $\bot\from 2^k\alpha_k\in T$, i.e., $k\in V_\alpha$. Thus, $k\in V_\alpha$ for each $k\ge2$, i.e., $V_\alpha^c=\set{1}$ is bounded, so $\neg\alpha\in T$ by Proposition~\ref{p:unbounded}. Then, $\psi\from\neg\alpha\in T$ (its value is $\mz{y-1+\mz{x-y}}=0$) implies $\psi\in T$, i.e., $V_\psi$ is empty, which contradicts our assumption. Thus, $1\in V_\alpha$.

    Finally, by the claim in the proof of Proposition~\ref{p:1inred}, $V_{\vphi\from \frac{1}{2}}=V_\vphi\setminus\set{1}=V_\psi$, which implies $V_{(\vphi\from \frac{1}{2})\from \psi}$ is empty by Proposition~\ref{p:equal}. Since $(\vphi\from \half)\from\psi$ and $\alpha\from\half$ are provably equivalent, $V_{\alpha\from\frac{1}{2}}$ is empty by Remark~\ref{r:equiv}, i.e., $\alpha_2=\alpha\from\half\in T$. By Proposition~\ref{p4.3}, $V_\alpha=\set{1}$.
\end{proof}
\section{Approximated Strong Completeness}\label{5}
In the previous section, we established the compatibility of resolution sequences with negation, halving and truncated subtraction. These results show that the resolution sequence associated with a formula contains sufficient information to recover its truth value. We now use this observation to construct an evaluation function from an arbitrary maximal theory. Although the approximated strong completeness theorem itself is established, the construction below gives an explicit algebraic route from syntactic information in the theory to a semantic model.

The motivation for this result comes from the classical logic, where any maximal consistent theory $\Gamma$ admits a model $v:\mathcal{L}\to\set{T,F}$ given by 
$$v(\alpha)=\begin{cases}
    T,&\text{if }\alpha\in \Gamma;\\
    F, &\text{if }\neg\alpha\in \Gamma.
\end{cases}$$
In the continuous setting, however, the two cases considered above are not exhaustive. To overcome this difficulty, we use the resolution sequence.

\begin{theorem}\label{l1.1}
    A set of well-formed formulae is consistent if and only if it is satisfiable.
\end{theorem}
\begin{proof}
    Let $\Gamma\subseteq\mathcal{L}$. First, assume that $\Gamma$ is inconsistent. Then, $\Gamma\vdash\bot$. By the soundness theorem, we get that $\Gamma\vDash\bot$. So, every evaluation function satisfying $\Gamma$ sends $\bot\mapsto 0$. But $\bot\mapsto1$ for each evaluation function. Therefore, no evaluation function satisfies $\Gamma$, i.e., $\Gamma$ is unsatisfiable.

    Conversely, assume that $\Gamma$ is consistent. Then there exists a maximal theory $T\supseteq \Gamma$. Define a $v:\mathcal{L}\to[0,1]$ function by $v(\alpha)=\displaystyle\sum_{i\in V_\alpha}2^{-i}$, where $V_\alpha$ is obtained using the resolution sequence of $\alpha$ given $T$. By Proposition~\ref{p4.1}, $v(\gamma)=0$ for each $\gamma\in T$, and hence for each $\gamma\in\Gamma$. It remains to show that $v$ is an evaluation function.
    \begin{enumerate}[label=(\alph*)]
        \item $v(\bot)=1$: since $\vdash\neg\bot$, $\neg\bot\in T$, so $V_\bot=\mathbb{N}$ by Proposition~\ref{p4.2}.
        \item $v(\neg\alpha)=1-v(\alpha)$: if $V_\alpha$ is empty, then $\alpha\in T$, so $\neg\neg\alpha\in T$ and $V_{\neg\alpha}=\mathbb{N}$ by Proposition~\ref{p4.2}. If $V_\alpha$ is finite and non-empty with $\max V_\alpha=n$, then by Proposition~\ref{p4.4}, $\sum_{i\in V_\alpha}2^{-i}+\sum_{i\in V_{\neg\alpha}}2^{-i}=\sum_{i=1}^n2^{-i}+2^{-n}=1$. If $V_\alpha$ is infinite, then $V_{\neg\alpha}=\mathbb{N}\setminus V_\alpha$ by Corollary~\ref{c4.5}, so the two sums add up to $1$.
        \item $v(\half\vphi)=\half v(\vphi)$: if $\neg\vphi\in T$, then $V_\vphi=\mathbb{N}$ and $V_{\frac{1}{2}\vphi}=\set{1}$ by Propositions~\ref{p4.2} and~\ref{p:half1}. Otherwise, $1\notin V_{\frac{1}{2}\vphi}$ and $V_{\frac{1}{2}\vphi}=\set{k+1|k\in V_\vphi}$ by Propositions~\ref{p:half1} and~\ref{p:half2}.
        \item $v(\vphi\from\psi)=\mz{v(\vphi)-v(\psi)}$: let $\alpha=\vphi\from\psi$. If $V_\vphi=V_\psi$, then $V_\alpha$ is empty by Proposition~\ref{p:equal}, and $v(\vphi)=v(\psi)$. If $\min V_\vphi\Delta V_\psi\in V_\psi$, then $\alpha\in T$ by Proposition~\ref{p:psiwins}, so $V_\alpha$ is empty, and $v(\vphi)\le v(\psi)$. If $\min V_\vphi\Delta V_\psi\in V_\vphi$ and $\neg\vphi\in T$, then $V_\alpha=V_{\neg\psi}$ by Proposition~\ref{p:negphi}, so $v(\alpha)=1-v(\psi)=v(\vphi)-v(\psi)$ by (b).

        It remains to consider the pairs $\vphi,\psi$ with $\min V_\vphi\Delta V_\psi\in V_\vphi$ and $\neg\vphi\notin T$; call such a pair \emph{admissible}. Then $\neg\psi\notin T$ as well, so $V_\vphi^c$ and $V_\psi^c$ are unbounded by Proposition~\ref{p:unbounded}; hence $V_\vphi$ and $V_\psi$ are exactly the sets of positions of the digit $1$ in the binary expansions of $v(\vphi)$ and $v(\psi)$ that do not end in $1$'s, and $0\le v(\psi)<v(\vphi)<1$. We prove, by induction on $N$, that for every admissible pair, $V_\alpha\cap(N)$ coincides with the set of positions $i\le N$ of the digit $1$ in the binary expansion of $v(\vphi)-v(\psi)$ that does not end in $1$'s. This gives $v(\alpha)=v(\vphi)-v(\psi)$. Let $n=\min V_\vphi\Delta V_\psi$.
        \begin{itemize}
            \item If $n>1$, then $1\notin V_\alpha$ by Proposition~\ref{p:below}, and $v(\vphi)-v(\psi)<\frac12$. By Proposition~\ref{p:shift}, the pair $S_1\vphi,S_1\psi$ is admissible, $v(S_1\vphi)-v(S_1\psi)=2(v(\vphi)-v(\psi))$, and $V_{S_1\vphi\from S_1\psi}=\set{k-1|k\in V_\alpha}$. So the claim for $N$ follows from the claim for $N-1$.
            \item If $n=1$ and $V_\vphi\Delta V_\psi=\set{1}$, then $V_\alpha=\set{1}$ by Proposition~\ref{p:only1}, and $v(\vphi)-v(\psi)=\frac12$.
            \item If $n=1$ and $m=\min (V_\vphi\Delta V_\psi)\setminus\set{1}\in V_\vphi$, then $1\in V_\alpha$ by Proposition~\ref{p:1in} and $v(\vphi)-v(\psi)>\frac12$. The pair $S_1(\vphi\from2^{-1}),S_1\psi$ is admissible, the difference of its values is $2(v(\vphi)-v(\psi))-1$, and $V_{S_1(\vphi\from2^{-1})\from S_1\psi}=\set{k>0|k+1\in V_\alpha}$ by Proposition~\ref{p:1inred}. So the claim for $N$ follows from the claim for $N-1$.
            \item If $n=1$, $m=\min (V_\vphi\Delta V_\psi)\setminus\set{1}\in V_\psi$ and either $V_\vphi\Delta V_\psi=\set{1,m}$ or $t=\min (V_\vphi\Delta V_\psi)\setminus\set{1,m}\in V_\vphi$, then $V_\alpha\cap(m)=\set{2,\dots,m}$ by Propositions~\ref{p:1out}, \ref{p:mid}, \ref{p:nin} and~\ref{p:nin2}, and $v(\vphi)-v(\psi)=\sum_{p=2}^m2^{-p}+2^{-m}(v(S_m\vphi)-v(S_m\psi))$ with $0\le v(S_m\vphi)-v(S_m\psi)<1$. By Proposition~\ref{p:redphi}, $k\in V_{S_m\vphi\from S_m\psi}$ if and only if $m+k\in V_\alpha$. If $V_\vphi\Delta V_\psi=\set{1,m}$, then $V_{S_m\vphi}=V_{S_m\psi}$ and $V_{S_m\vphi\from S_m\psi}$ is empty by Proposition~\ref{p:equal}; otherwise, the pair $S_m\vphi,S_m\psi$ is admissible and the claim for $N$ follows from the claim for $N-m$.
            \item If $n=1$, $m=\min (V_\vphi\Delta V_\psi)\setminus\set{1}\in V_\psi$ and $t=\min (V_\vphi\Delta V_\psi)\setminus\set{1,m}\in V_\psi$, then $V_\alpha\cap(m)=\set{2,\dots,m-1}$ by Propositions~\ref{p:1out}, \ref{p:mid} and~\ref{p:nout}. Let $\vphi'=\neg\half\neg S_m\vphi$ and $\psi'=\half S_m\psi$. By (b) and (c), $v(\vphi')-v(\psi')=\frac12+\frac12(v(S_m\vphi)-v(S_m\psi))\in[0,\frac12)$ and $v(\vphi)-v(\psi)=\sum_{p=2}^{m-1}2^{-p}+2^{-m+1}(v(\vphi')-v(\psi'))$. By Proposition~\ref{p:redpsi}, $k\in V_{\vphi'\from\psi'}$ if and only if $m+k-1\in V_\alpha$. The pair $\vphi',\psi'$ is admissible ($1\in V_{\vphi'}\setminus V_{\psi'}$ as in the proof of Proposition~\ref{p:redpsi}, and $v(\vphi')<1$, so $\neg\vphi'\notin T$), and, as $m\ge 2$, the claim for $N$ follows from the claim for $N-m+1$.
        \end{itemize}
    \end{enumerate}
    Therefore, $v$ is an evaluation function, and it is a model of $T$, and hence, of $\Gamma$.
\end{proof}
Thus, the resolution sequence provides a direct bridge from maximal theories to numerical semantics: the binary information extracted syntactically from a formula determines its truth value. In this way, the completeness construction is driven by the algebraic behaviour of the resolution sequences.
\begin{corol}
    Let $\Gamma\subseteq\mathcal{L}$ and $\alpha\in\mathcal{L}$. Then, $\Gamma\vDash\alpha$ if and only if $\Gamma\vdash \alpha\from 2^{-n}$ for each $n>0$.
\end{corol}
\begin{proof}
    If $\Gamma\vdash \alpha\from 2^{-n}$ for each $n>0$, then by the soundness theorem every evaluation function $v$ satisfying $\Gamma$ has $\mz{v(\alpha)-2^{-n}}=0$ for each $n$, i.e., $v(\alpha)=0$. So, $\Gamma\vDash\alpha$.

    Conversely, let $\Gamma\vDash\alpha$ and suppose that $\Gamma\nvdash\alpha\from 2^{-n}$ for some $n>0$. Let $\gamma=2^{-n-1}\from\alpha$. If $\Gamma\cup\set{\gamma}$ were inconsistent, then by the weak deduction theorem $\Gamma\vdash\bot\from k\gamma$ for some $k\ge0$; since $(\alpha\from2^{-n})\from(\bot\from k\gamma)$ takes the value $0$ under every evaluation function (if $v(\alpha)>2^{-n}$, then $v(\gamma)=0$ and $v(\bot\from k\gamma)=1$), it is provable by the weak completeness theorem, and $\Gamma\vdash\alpha\from 2^{-n}$, a contradiction. So, $\Gamma\cup\set{\gamma}$ is consistent, and by Theorem~\ref{l1.1} there is an evaluation function $v$ satisfying $\Gamma\cup\set{\gamma}$. Then $v(\gamma)=0$, i.e., $v(\alpha)\ge 2^{-n-1}>0$, which contradicts $\Gamma\vDash\alpha$.
\end{proof}

\section{Conclusion}

In this paper, we have addressed several questions raised in \cite{JK}. In particular, we have derived \ref{C8} from \ref{C1}--\ref{C7}, thereby resolving a conjecture from \cite{JK} and providing a more natural axiomatic description of continuous algebras. Building on this algebraic framework, we have successfully provided an algebraic proof of the approximated strong completeness theorem for CPL. Unlike the existing model-theoretic approach, our proof explicitly constructs an evaluation, digit by digit, from a given maximal theory, without appealing to ultrafilters or compactness. The development of continuous filters and ideals, their correspondence with syntactic theories, and the characterization of maximality provide the essential algebraic machinery for this construction. We establish continuous algebras as a good fit for studying continuous logic. Thus, continuous algebras may be studied independently in the future to learn more about the continuous logic, similar to how boolean algebras are studied. 

Beyond the completeness result itself, we believe that the model-construction technique developed here may prove useful in other algebraic and many-valued logical systems. Exploring its applicability to obtain explicit models from abstract existence results is a promising direction for future research.

\appendix
\section{Appendix}\label{app}
This appendix contains the detailed verifications for the claims in the propositions of Section~\ref{4}. Each lemma below verifies that a formula introduced in the proof of the indicated result is provable. We do so by showing that each formula takes the value $0$ under every evaluation function $v$ and using weak completeness theorem. The notation is that of the corresponding proof in the main text.

\begin{lemma}[for Proposition~\ref{p4.1}]\label{a:p41}
    Let $n,m\in\mathbb{N}$ with $2^m>n$. Then $v({(\bot\itai 2^{m}\alpha)}\itai{(\bot\itai n\alpha)})=0$ for every evaluation function $v$.
\end{lemma}
\begin{proof}
    Let $v$ be any evaluation function and let $v(\alpha)=a$. Then $v(\red{(\bot\itai 2^{m}\alpha)}\itai\blue{(\bot\itai n\alpha)})=\mz{\red{\mz{1-2^{m}a}}-\blue{\mz{1-na}}}$.
    \begin{enumerate}[label=Case \arabic*.]
        \item If $1\le2^{m}a$, then $\red{\mz{1-2^{m}a}}=0$, and hence $v(\red{(\bot\itai 2^{m}\alpha)}\itai\blue{(\bot\itai n\alpha)})=0$.
        \item If $1>2^{m}a$, then $1>na$, so that $\red{\mz{1-2^{m}a}}=1-2^{m}a$ and $\blue{\mz{1-na}}=1-na$. Thus $$v(\red{(\bot\itai 2^{m}\alpha)}\itai\blue{(\bot\itai n\alpha)})=\mz{1-2^{m}a-1+na}=\mz{(n-2^{m})a}=0.$$
    \end{enumerate}
\end{proof}

\begin{lemma}[for Proposition~\ref{p4.2}, first part]\label{a:p42a}
    In the notation of the proof of Proposition~\ref{p4.2}, where $$\alpha_{n+1}=\alpha\from2^{-1}\from2^{-2}\from\dots \from 2^{-n}$$ for each $1\le n\le k$, the formula $\xi=((\bot\from 2^{k+1}\alpha_{k+1})\from (\bot \from 2^k\alpha_{k}))\from 2^{k+1}\neg\alpha$ satisfies $v(\xi)=0$ for every evaluation function $v$.
\end{lemma}
\begin{proof}
    Let $v$ be any evaluation function. Let $v(\alpha)=a$ and $v(\alpha_n)=a_n$ for $2\le n\le k+1$. Thus, $a_n=\mz{a-2^{-1}-2^{-2}-\dots-2^{-n+1}}=\mz{a+2^{-n+1}-1}$.
    \begin{enumerate}[label=Case \arabic*.]
        \item If $a\le 1-2^{-k+1}$, then
        \begin{align*}
            &v((\red{(\bot\from 2^{k+1}\alpha_{k+1})}\from\blue{ (\bot \from 2^k\alpha_{k})})\from \green{2^{k+1}\neg\alpha})\\&=\mz{\red{\mz{1-2^{k+1}a_{k+1}}}-\blue{\max\{0, 1-}  \blue{2^ka_{k}\}}-\green{2^{k+1}(1-a)}}\\&=\mz{\red{\mz{1-2^{k+1}\mz{a-1+2^{-k}}}}-\blue{\mz{1-2^k\mz{a-1+2^{-k+1}}}}-\green{2^{k+1}(1-a)}}\\&=\mz{\red{\mz{1-2^{k+1}\mz{a-1+2^{-k}}}}-\blue{1}-\green{2^{k+1}(1-a)}}\\&=0.
        \end{align*}
        \item If $1-2^{-k+1}<a<1-2^{-k}$, then $a_{k+1}=0$ and $a_k=a-1+2^{-k+1}$, where $2^k(1-a)-1>0$. Hence
        \begin{align*}
        &v((\red{(\bot\from 2^{k+1}\alpha_{k+1})}\from\blue{ (\bot \from 2^k\alpha_{k})})\from \green{2^{k+1}\neg\alpha})\\&=\mz{\red{\mz{1-2^{k+1}a_{k+1}}}-\blue{\mz{1-2^ka_{k}}}-\green{2^{k+1}(1-a)}}
        \\&=\mz{\red{1}-\blue{\mz{1-2^k(a-1)-2}}-\green{2^{k+1}(1-a)}}
        \\&=\mz{\red{1}-\blue{(2^k(1-a)-1)}-\green{2^{k+1}(1-a)}}
        \\&=\mz{2-3\cdot2^{k}(1-a)}
        \\&=0,
        \end{align*}
        since $1-a>2^{-k}$.

        \item If $a\ge 1-2^{-k}$, then $a>1-2^{-k+1}$ and $2^k(1-a)\le 1$. So,
        \begin{align*}
            &v((\red{(\bot\from 2^{k+1}\alpha_{k+1})}\from\blue{ (\bot \from 2^k\alpha_{k})})\from \green{2^{k+1}\neg\alpha})\\&=\mz{\red{\mz{1-2^{k+1}a_{k+1}}}-\blue{\mz{1-2^ka_{k}}}-\green{2^{k+1}(1-a)}}
            \\&=\mz{\red{\mz{1-2^{k+1}\mz{a-1+2^{-k}}}}-\blue{\mz{1-2^k\mz{a-1+2^{-k+1}}}}-\green{2^{k+1}(1-a)}}
            \\&=\mz{\red{\mz{1-2^{k+1}(a-1)-2}}-\blue{\mz{1-2^k(a-1)-2}}-\green{2^{k+1}(1-a)}}
            \\&=\mz{\red{\mz{2^{k+1}(1-a)-1}}-\blue{\mz{2^k(1-a)-1}}-\green{2^{k+1}(1-a)}}
            \\&=\mz{\red{\mz{2^{k+1}(1-a)-1}}-\green{2^{k+1}(1-a)}}\\&=0.
        \end{align*}
    \end{enumerate}
\end{proof}

\begin{lemma}[for Proposition~\ref{p4.2}, converse]\label{a:p42b}
    Let $m,k$ be positive integers with $2^{-k}<1/m$, and let $a\in[0,1]$. Then
    $$\mz{\red{1-\mz{1-2^{k+1}\mz{a-1+2^{-k}}}}-\blue{2\mz{1-m(1-a)}}}=0.$$
    In particular, in the notation of the proof of Proposition~\ref{p4.2}, if $\alpha_{k+1}=\alpha\from2^{-1}\from2^{-2}\from\dots\from2^{-k}$, then $\xi=\neg(\bot\from2^{k+1}\alpha_{k+1})\from2(\bot\from m(\neg \alpha))$ satisfies $v(\xi)=0$ for every evaluation function $v$.
\end{lemma}
\begin{proof}
    Let $v$ be an evaluation function and let $v(\alpha)=a, v(\alpha_{k+1})=a_{k+1}$. If $\alpha_{k+1}=\alpha\from2^{-1}\from2^{-2}\from\dots\from2^{-k}$, then $v(\red{\neg(\bot\from2^{k+1}\alpha_{k+1})}\from\blue{2(\bot\from m(\neg \alpha))})=\mz{\red{1-\mz{1-2^{k+1}a_{k+1}}}-\blue{2\mz{1-m(1-a)}}}=\mz{\red{1-\mz{1-2^{k+1}\mz{a-1+2^{-k}}}}-\blue{2\mz{1-m(1-a)}}}$. We show that this is $0$ for every $a\in[0,1]$.
    \begin{enumerate}[label=Case \arabic*.]
        \item If $a\le1-2^{-k}$, $\mz{\red{1-\mz{1-2^{k+1}\mz{a-1+2^{-k}}}}-\blue{2\mz{1-m(1-a)}}}=\mz{\red{1-1}-\blue{2\mz{1-m(1-a)}}}=0$.
        \item If $1-2^{-k}<a<1-2^{-k-1}$, then $a>1-\frac{1}{m}$. 
        \begin{align*}
            v(\xi)&=\mz{\red{1-\mz{1-2^{k+1}\mz{a-1+2^{-k}}}}-\blue{2\mz{1-m(1-a)}}}\\
            &=\mz{\red{1-\mz{1-2^{k+1}(a-1)-2}}-\blue{2(1-m(1-a))}}\\
            &= \mz{\red{1-\mz{2^{k+1}(1-a)-1}}-\blue{2(1-m(1-a))}}\\
            &=\mz{1-2^{k+1}(1-a)+1+2m(1-a)-2}\\
            &=\mz{(1-a)(2m-2^{k+1})}\\
            &=0,
        \end{align*}
        as $m<2^k$.
        \item If $a\ge 1-2^{-(k+1)}$, then $a>1-2^{-k}$ and $a>1-\frac{1}{2m}$. 
        \begin{align*}
            v(\xi)&=\mz{\red{1-\mz{1-2^{k+1}\mz{a-1+2^{-k}}}}-\blue{2\mz{1-m(1-a)}}}\\
            &=\mz{\red{1-\mz{1-2^{k+1}(a-1)-2}}-\blue{2(1-m(1-a))}}\\
            &=\mz{\red{1-\mz{2^{k+1}(1-a)-1}}-\blue{2(1-m(1-a))}}\\
            &=\mz{2m(1-a)-1}=0.
        \end{align*}
    \end{enumerate}
\end{proof}

\begin{lemma}[for Proposition~\ref{p:unbounded}]\label{a:unb}
    In the notation of the proof of Proposition~\ref{p:unbounded}, $\xi=\red{\neg(\bot\from2^{k+1}\vphi_{k+1})}\from \blue{2(\bot\from r(\bot\from 2^n\vphi_n))}$ satisfies $v(\xi)=0$ for every evaluation function $v$.
\end{lemma}
\begin{proof}
    Let $v$ be an evaluation function and denote $v(\vphi_n)$ by $x$. Then
    \begin{align*}
    v(\xi)&=v(\red{\neg(\bot\from2^{k+1}\vphi_{k+1})}\from \blue{2(\bot\from r(\bot\from 2^n\vphi_n))})\\
    &=\mz{\red{1-\mz{1-2^{k+1}\mz{x-\sum_{p=n+1}^{k}2^{-p}}}}-2\blue{\mz{1-r\mz{1-2^nx}}}}.
    \end{align*} 
    If $x\ge 2^{-n}$, then $\blue{\mz{1-r\mz{1-2^nx}}}=\blue{1}$, in which case $v(\xi)=0$. Otherwise, let $a=2^{n}x<1$. Since $\sum_{p=n+1}^{k}2^{-p}=2^{-n}(1-2^{-(k-n)})$, 
    $$v(\xi)=\mz{\red{1-\mz{1-2^{(k-n)+1}\mz{a-1+2^{-(k-n)}}}}-\blue{2\mz{1-r(1-a)}}},$$ which is $0$ by Lemma~\ref{a:p42b} (with $k-n$ and $r$ in place of $k$ and $m$).
\end{proof}
From now on, we only mention the cases which must be verified. The calculation is similar to that in lemma \ref{a:p41}-\ref{a:unb}.
\begin{lemma}[for Proposition~\ref{p4.4}, base case]\label{a:p44a}
    For every positive integer $r$, $\xi=(\bot\from2\alpha)\from (\bot\from r (\bot\from 2\neg\alpha))$ satisfies $v(\xi)=0$ for every evaluation function $v$.
\end{lemma}
\begin{proof}
    Let $v$ be an evaluation function and let $v(\alpha)=a$. Consider the cases $a\ge 0.5$ and $a<0.5$.
\end{proof}

\begin{lemma}[for Proposition~\ref{p4.4}, inductive step]\label{a:p44b}
    In the notation of the proof of Proposition~\ref{p4.4}, $\xi=\red{(\bot\from 2^k(\neg\alpha)_k)}\from\blue{(\bot\from r(\bot\from2^k\alpha_k))}$ satisfies $v(\xi)=0$ for every evaluation function $v$.
\end{lemma}
\begin{proof}
    Let $v$ be an evaluation function and let $v(\alpha)=a$. 
    \begin{align*}
        v(\xi)&=v(\red{(\bot\from2^k(\neg\alpha)_k)}\from \blue{(\bot\from r(\bot\from2^k\alpha_k))})\\
        &=\max\{0,\red{\mz{1-2^k v((\neg\alpha)_k)}}-\blue{\max\{0,1-r}\blue{\mz{1-2^kv(\alpha_k)}\}}\}\\
        &=\max\{0,\red{\mz{1-2^k \mz{1-a-\sum_{j\le q}2^{-s_j}}}}-\blue{\max\{0,1-r\max\{0,1-2^k\max\{0,a-}\blue{\sum_{i\le p}2^{-r_i}\}\}\}}\}\\
        &=\max\{0,\red{\mz{1-2^k \mz{2^{-k+1}+\sum_{i\le p}2^{-r_i}-a}}}-\blue{\max\{0,1-r\max\{0,1-2^k\max\{0,a-}\blue{\sum_{i\le p}2^{-r_i}\}\}\}}\}.
    \end{align*}
    Consider the cases $a\ge \sum_{i\le p}2^{-r_i}+2^{-k+1}$, $a\le \sum_{i\le p}2^{-r_i}$ and $\sum_{i\le p}2^{-r_i}<a< \sum_{i\le p}2^{-r_i}+2^{-k+1}$.
\end{proof}

\begin{lemma}[for Proposition~\ref{p4.4}, overlap]\label{a:p44c}
    In the notation of the proof of Proposition~\ref{p4.4}, $v(\red{\alpha_{k+1}}\from(\blue{\bot\from 2^k (\neg\alpha)_k}))=0$ for every evaluation function $v$.
\end{lemma}
\begin{proof}
    Let $v$ be an evaluation function and let $v(\alpha)=a$. So,
    \begin{align*}
        v(\red{\alpha_{k+1}}\from(\blue{\bot\from 2^k (\neg\alpha)_k}))&=\mz{\red{\mz{v(\alpha_k)-2^{-k}}}-\blue{\mz{1-2^kv((\neg\alpha)_k)}}}\\
        &=\mz{\red{\mz{a-\sum_{i\le p}2^{-r_i}-2^{-k}}}-\blue{\mz{1-2^k\mz{1-a-\sum_{j\le q}2^{-s_j}}}}}\\
        &=\mz{\red{\mz{a-\sum_{i\le p}2^{-r_i}-2^{-k}}}-\blue{\mz{1-2^k\mz{1-a-1+2^{-k+1}+\sum_{i\le p}2^{-r_i}}}}}\\
        &=\mz{\red{\mz{a-\sum_{i\le p}2^{-r_i}-2^{-k}}}-\blue{\mz{1-2^k\mz{2^{-k+1}+\sum_{i\le p}2^{-r_i}-a}}}}.
    \end{align*}
    Consider the cases $a\le \sum_{i\le p}2^{-r_i}+2^{-k}$, $a\ge \sum_{i\le p}2^{-r_i}+2^{-k+1}$ and $\sum_{i\le p}2^{-r_i}+2^{-k}< a<\sum_{i\le p}2^{-r_i}+2^{-k+1}$.
\end{proof}

\begin{lemma}[for Proposition~\ref{p4.4}, last step]\label{a:p44d}
    In the notation of the proof of Proposition~\ref{p4.4} (with $k=n$ and $R=\sum_{i\le p}2^{-r_i}$), $v((\bot\from 2^n(\neg\alpha)_n)\from 2^n\alpha_{n+1})=0$ for every evaluation function $v$.
\end{lemma}
\begin{proof}
    For any evaluation function $v$ with $v(\alpha)=a$, we have $v(\alpha_{n+1})=\mz{a-R-2^{-n}}$ and $v((\neg\alpha)_n)=\mz{2^{-n+1}+R-a}$. Put $c=a-R-2^{-n}$. If $c\le 0$, then $2^{-n+1}+R-a\ge 2^{-n}$, so $v(\bot\from2^n(\neg\alpha)_n)=0$. If $c>0$, then $v(\bot\from2^n(\neg\alpha)_n)=\mz{1-2^n\mz{2^{-n}-c}}\le 2^nc=2^nv(\alpha_{n+1})$. In both cases $v((\bot\from 2^n(\neg\alpha)_n)\from 2^n\alpha_{n+1})=0$.
\end{proof}

\begin{lemma}[for Proposition~\ref{p:negphi}, base case, first formula]\label{a:neg1}
    For every evaluation function $v$, $v((\red{(\bot\from2\alpha)}\from\blue{(\bot\from2(\neg\psi))})\from2\neg\vphi)=0$, where $\alpha=\vphi\from\psi$.
\end{lemma}
\begin{proof}
    Let $v$ be an evaluation function and denote $v(\vphi)$ and $v(\psi)$ by $x,y$ respectively. Then,

    \begin{align*}
        v((\red{(\bot\from2\alpha)}\from\blue{(\bot\from2(\neg\psi))})\from2\neg\vphi)&=\mz{\red{\mz{1-2\mz{x-y}}}-\blue{\mz{2y-1}}+2x-2}.
    \end{align*}
    Consider the cases $x\le y\le0.5$, $y\le 0.5,x$ and $y>0.5$.
\end{proof}

\begin{lemma}[for Proposition~\ref{p:negphi}, base case, second formula]\label{a:neg2}
    For every evaluation function $v$, $$v((\red{(\bot\from2(\neg\psi))}\from\blue{(\bot\from2\alpha)})\from2\neg\vphi)=0,$$ where $\alpha=\vphi\from\psi$.
\end{lemma}
\begin{proof}
    Let $v$ be an evaluation function and denote $v(\vphi)$ and $v(\psi)$ by $x,y$ respectively. Then,
    \begin{align*}
        v((\red{(\bot\from2(\neg\psi))}\from\blue{(\bot\from2\alpha)})\from2\neg\vphi)
        &=\mz{\red{\mz{2y-1}}-\blue{\mz{1-2\mz{x-y}}}+2x-2}.
    \end{align*}
    Consider the cases $y\le 0.5$, $x\le y$ an $x>y>0.5$.
\end{proof}

\begin{lemma}[for Proposition~\ref{p:negphi}, inductive step, first formula]\label{a:neg3}
    In the notation of the proof of Proposition~\ref{p:negphi}, $v((\red{(\bot\from2^k\alpha_k)}\from\blue{(\bot\from 2^k(\neg\psi)_k)})\from 2^k\neg\vphi)=0$ for every evaluation function $v$.
\end{lemma}
\begin{proof}
    Let $v$ be an evaluation function and denote $v(\vphi)$ and $v(\psi)$ by $x$ and $y$ respectively.

    \begin{align*}
        &v((\red{(\bot\from2^k\alpha_k)}\from\blue{(\bot\from 2^k(\neg\psi)_k)})\from 2^k\neg\vphi)\\
        &=\mz{\red{\mz{1-2^k\mz{x-z}}}-\blue{\mz{1-2^k\mz{1-z}}}-2^{k}(1-x)},
    \end{align*}
    where $z=y+\sum_{j=1}^m2^{-p_j}$. 
    Consider the cases $x\ge z$, $x<z\le 1-2^{-k}$ and $x<z$ and $z>1-2^{-k}$.
\end{proof}

\begin{lemma}[for Proposition~\ref{p:negphi}, inductive step, second formula]\label{a:neg4}
    In the notation of the proof of Proposition~\ref{p:negphi}, $v((\red{(\bot\from2^k(\neg\psi)_k)}\from\blue{(\bot\from 2^k\alpha_k)})\from 2^k\neg\vphi)=0$ for every evaluation function $v$.
\end{lemma}
\begin{proof}
    Let $v$ be an evaluation function and denote $v(\vphi)$ and $v(\psi)$ by $x$ and $y$ respectively. Then,
    \begin{align*}
        &v((\red{(\bot\from2^k(\neg\psi)_k)}\from\blue{(\bot\from 2^k\alpha_k)})\from 2^k\neg\vphi)\\&=\mz{\red{\mz{1-2^k\mz{1-z}}}-\blue{\mz{1-2^k\mz{x-z}}}-2^{k}(1-x)},
    \end{align*}
    where $z=y+\sum_{j=1}^m2^{-p_j}$.
    Consider the cases $z\le 1-2^{-k}$, $x\le z$ and $1\ge x>z>1-2^{-k}$.
\end{proof}

\begin{lemma}[for Proposition~\ref{p:equal}, first formula]\label{a:eq1}
    In the notation of the proof of Proposition~\ref{p:equal}, $$v((\red{(\bot\from 2^n\vphi_n)}\from\blue{(\bot\from 2^n\alpha)})\from\green{2^{n-n_m}(\bot\from2^{n_m}\psi_{n_m})})=0$$ for every evaluation function $v$.
\end{lemma}
\begin{proof}
    Let $v$ be an evaluation function and denote $v(\vphi)$ and $v(\psi)$ by $x$ and $y$ respectively.

    \begin{align*}
        v(\red{(\bot\from 2^n\vphi_n)})
        &=\red{\mz{1-2^n\mz{x_1-2^{-n_m}}}}\\
        v(\green{\bot\from 2^{n_m}\psi_{n_m}})
        &=\green{\mz{1-2^{n_m}\mz{y_1}}}\\
        v(\blue{\bot\from 2^n\alpha})
        &=\blue{\mz{1-2^n\mz{x_1-y_1}}},
    \end{align*}
    where $y-y_1=x-x_1=\sum_{i<m}2^{-n_i}$. 
    Consider the following cases:
    \begin{enumerate}[label=Case \arabic*.]
        \item $x_1\ge 2^{-n_m}+2^{-n}$.
        \item $x_1\le y_1$.
        \item $y_1\le 0$.
        \item $2^{-n_m}+2^{-n}>x_1>y_1>0$, $y_1<x_1\le 2^{-n_m}$ and $x_1-y_1\ge 2^{-n}$.
    \item $2^{-n_m}+2^{-n}>x_1>y_1>0$, $y_1<x_1\le 2^{-n_m}$ and $x_1-y_1<2^{-n}$.
    \item $2^{-n_m}+2^{-n}>x_1>y_1>0$, $x_1> 2^{-n_m}$ and $y_1\ge 2^{-n_m}$.
    \item $2^{-n_m}+2^{-n}>x_1>y_1>0$, $x_1> 2^{-n_m}$ and $y_1< 2^{-n_m}$.
    \end{enumerate}
\end{proof}

\begin{lemma}[for Proposition~\ref{p:equal}, second formula]\label{a:eq2}
    In the notation of the proof of Proposition~\ref{p:equal}, $$v((\red{(\bot\from 2^{n+1}\vphi_{n+1})}\from\blue{2(\bot\from2^{n}\alpha)})\from\green{2(\bot\from2^n\psi_n)})=0$$ for every evaluation function $v$.
\end{lemma}
\begin{proof}
    Let $v$ be an evaluation function and denote $v(\vphi)$ and $v(\psi)$ by $x$ and $y$ respectively.
    \begin{align*}
            v(\red{(\bot\from 2^{n+1}\vphi_{n+1})})
            &=\red{\mz{1-2^{n+1}\mz{x_1-2^{-n}}}}\\
            v(\green{\bot\from 2^{n}\psi_{n}})
            &=\green{\mz{1-2^{n}\mz{y_1}}}\\
            v(\blue{\bot\from 2^n\alpha})
            &=\blue{\mz{1-2^n\mz{x_1-y_1}}},
    \end{align*}
    where $x-x_1=y-y_1=\sum_{i\le m} 2^{-n_i}$.
    Consider the following cases:
    \begin{enumerate}[label=Case \arabic*.]
        \item $x_1-y_1<2^{-n-1}$.
        \item $y_1\le 2^{-n-1}$.
        \item $y_1\ge 2^{-n}$, $x_1>y_1$ and $y_2>0$.
        \item $2^{-n-1}<y_2<2^{-n}$ and $x_1-y_1>2^{-n-1}$.
    \end{enumerate}
\end{proof}

\begin{lemma}[for Proposition~\ref{p:equal}, third formula]\label{a:eq3}
    In the notation of the proof of Proposition~\ref{p:equal}, $$v(((\bot\from 2\red{(\bot\from 2^n\alpha)})\from\blue{(\bot\from 2^{n+1}\psi_{n+1})})\from\green{(\bot\from r(\bot\from 2^t\vphi_t))})=0$$ for every evaluation function $v$.
\end{lemma}
\begin{proof}
    Let $v$ be an evaluation function, and denote $v(\vphi)$ and $v(\psi)$ by $x$ and $y$, respectively.
    \begin{align*}
        &v(((\bot\from 2\red{(\bot\from 2^n\alpha)})\from\blue{(\bot\from 2^{n+1}\psi_{n+1})})\from\green{(\bot\from r(\bot\from 2^t\vphi_t))})\\
        &=\mz{1-2\red{\mz{1-2^n\mz{x-y}}}-\blue{\mz{1-2^{n+1}\mz{y-\sum_{i=1}^m 2^{-n_i}-2^{-n}}}}-\green{z}},
   \end{align*}
   where $\green{z}=\green{\mz{1-r\mz{1-2^t\mz{x-\sum_{n_j< t}2^{-n_j}}}}}$. Consider the following cases:
   \begin{enumerate}[label= Case \arabic*.]
        \item $x\ge 2^{-t}+\sum_{n_{j}<t}2^{-n_j}$.
        \item $y\le \sum_{i=1}^m 2^{-n_i}+2^{-n}$.
        \item $x\le y$.
        \item $2^{-t}+\sum_{n_j<t}2^{-n_j}>x>y>2^{-n}+\sum_{i=1}^m 2^{-n_i}$ and $(x-y)\le 2^{-n-1}$.
        \item $2^{-t}+\sum_{n_j<t}2^{-n_j}>x>y>2^{-n}+\sum_{i=1}^m 2^{-n_i}$ and $(x-y)> 2^{-n-1}$.
   \end{enumerate}
\end{proof}

\begin{lemma}[for Proposition~\ref{p:psiwins}]\label{a:psi}
    In the notation of the proof of Proposition~\ref{p:psiwins}, $$v((\alpha\from\red{(\bot\from 2^n\psi_n)})\from\blue{(\bot\from r(\bot\from 2^n \vphi_n))})=0$$ for every evaluation function $v$.
\end{lemma}
\begin{proof}
    Let $v$ be an evaluation function, and denote $v(\vphi)$ and $v(\psi)$ by $x$ and $y$, respectively.
    \begin{align*}
        v((\alpha\from\red{(\bot\from 2^n\psi_n)})\from\blue{(\bot\from r(\bot\from 2^n \vphi_n))})&=\mz{\mz{x-y}-\red{\mz{1-2^n\mz{y-\sum_{i\le m}2^{-n_i}}}}-\blue{z}},
    \end{align*}
    where $\blue{z}=\blue{\mz{1-r\mz{1-2^n\mz{x-\sum_{i\le m} 2^{-n_i}}}}}$. Consider the following cases:
    \begin{enumerate}[label= Case \arabic*.]
        \item $x\le y$.
        \item $y\le \sum_{i\le m}2^{-n_i}$.
        \item $x\ge 2^{-n}+\sum_{i\le m}2^{-n_i}$.
        \item $2^{-n}+\sum_{i\le m}2^{-n_i}>x>y>\sum_{i\le m}2^{-n_i}$.
    \end{enumerate}
\end{proof}

\begin{lemma}[for Proposition~\ref{p:below}]\label{a:below}
    In the notation of the proof of Proposition~\ref{p:below}, $v(\xi)=0$ for every evaluation function $v$, where $$\xi=((\red{(\bot\from 2^t\vphi_t)}\from \blue{2^{t-n_m}(\bot\from 2^{n_m}\psi_{n_m})})\from\green{2^{t-n+1}(\bot\from 2^{n-1}\alpha)})\from(\bot\from r(\bot\from 2^n\psi_n)).$$
\end{lemma}
\begin{proof}
    (If $m=0$, the blue term is omitted; then Cases 2, 6 and 8 below cannot occur, and the remaining computations hold with empty sums.) Let $v$ be an evaluation function and denote $v(\vphi)$ and $v(\psi)$ by $x$ and $y$ respectively. It follows that
    \begin{align*}
        v(\red{(\bot\from 2^t\vphi_t)})&=\red{\mz{1-2^t\mz{x-\sum_{i\le m}2^{-n_i}-\sum_{p=n}^{t-1}2^{-p}}}}=\red{\mz{1-2^{t}r}}\quad\text{(say)},\\
        v(\blue{\bot\from2^{n_m}\psi_{n_m}})&=\blue{\mz{1-2^{n_m}\mz{y-\sum_{i<m}2^{-n_i}}}}=\blue{b}\quad\text{(say)},\\
        v(\green{\bot\from 2^{n-1}\alpha})&=\green{\mz{1-2^{n-1}\mz{x-y}}}=\green{g}\quad\text{(say)},\\
        v(\bot\from r(\bot\from 2^n\psi_n))&=\mz{1-r\mz{1-2^n \mz{y-\sum_{i\le m}2^{-n_i}}}}=z\quad\text{(say)}.
    \end{align*}
    Thus, $$v(\xi)=\mz{\red{\mz{1-2^{t}r}}-2^{t-n_m}\blue{b}-2^{t-n+1}\green{g}-z}.$$
    Consider the following cases:
    \begin{enumerate}[label=Case \arabic*.]
        \item $y\ge x$.
        \item $y\le \displaystyle\sum_{i< m}2^{-n_i}$.
        \item $y\ge \displaystyle\sum_{i\le m}2^{-n_i}+2^{-n}$.
        \item $x\ge \displaystyle\sum_{i\le m}2^{-n_i}+\displaystyle\sum_{p=n}^{t-1}2^{-p}+2^{-t}$.

        For the remaining cases, assume otherwise; in particular $x<\displaystyle\sum_{i\le m}2^{-n_i}+2^{-n+1}-2^{-t}$, so that $\red{\mz{1-2^tr}}=\red{1-2^tr}$.
        \item $\red{r}=\blue{b}=0$.
        \item $\red{r}=\green{g}=0$.
        \item $\red{r}=0\ne \blue{b}\green{g}$.
        \item $\green{g}=0$.
        \item $\blue{b}=0$.
        \item $\red{r}\blue{b}\green{g}\ne 0$.
    \end{enumerate}
\end{proof}

\begin{lemma}[for Proposition~\ref{p:shift}, $V_{\vphi'}$, base case]\label{a:shift1}
    For every evaluation function $v$, the formulas $$\xi=(\bot\from2(\neg(\bot\from2\vphi_2)))\from(\bot\from2^2\vphi_2)$$ and $$\chi=(\bot\from2^2\vphi_2)\from(\bot\from2(\neg(\bot\from2\vphi_2)))$$ satisfy $v(\xi)=v(\chi)=0$.
\end{lemma}
\begin{proof}
    Let $v$ be an evaluation map and let $v(\vphi_2)=a$. Then, 
    \begin{align*}
        v(\xi)&=\mz{\mz{1-2(1-\mz{1-2a})}-\mz{1-2^2a}}.
    \end{align*} 
    Consider the cases $a\ge 2^{-1}$ and $a< 2^{-1}$. Moreover, 
    \begin{align*}
        v(\chi)&=\mz{-\mz{1-2(1-\mz{1-2a})}+\mz{1-2^2a}}.
    \end{align*}
    Consider the cases, $a\ge 2^{-2}$ and $a<2^{-2}$.
\end{proof}

\begin{lemma}[for Proposition~\ref{p:shift}, $V_{\vphi'}$, inductive step]\label{a:shift2}
    In the notation of the proof of Proposition~\ref{p:shift}:
    \begin{enumerate}
        \item if $1\in V_\vphi$, then $\xi=(\bot\from2^k(\neg(\bot\from2\vphi_2))_k)\from(\bot\from 2^{k+1}\vphi_{k+1})$ and $\chi=(\bot\from 2^{k+1}\vphi_{k+1})\from(\bot\from2^k(\neg(\bot\from2\vphi_2))_k)$ satisfy $v(\xi)=v(\chi)=0$ for every evaluation function $v$;
        \item if $1\notin V_\vphi$, then $\xi=((\bot\from2^k(\neg(\bot\from2\vphi_2))_k)\from(\bot\from 2^{k+1}\vphi_{k+1}))\from (\bot\from r(\bot\from 2\vphi))$ satisfies $v(\xi)=0$ for every evaluation function $v$.
    \end{enumerate}
\end{lemma}
\begin{proof}
    \begin{enumerate}
        \item Let $1\in V_\vphi$. Let $v$ be an evaluation map and $v(\vphi)=x$. Then,
        \begin{align*}
            v(\xi)
            &=\mz{\mz{1-2^k\mz{1-\mz{1-2\mz{x-2^{-1}}}-\\ &\sum_{i=1}^m2^{-n_i+1}}}-\mz{1-2^{k+1}\mz{x-\sum_{i=1}^m2^{-n_i}-2^{-1}}}}.
        \end{align*}
        Consider the cases $x\ge 2^{-1}$ and $x<2^{-1}$.
        For the converse, consider $\chi=(\bot\from 2^{k+1}\vphi_{k+1})\from(\bot\from2^k(\neg(\bot\from2\vphi_2))_k)$.
        \begin{align*}
            v(\chi)
            &=\mz{-\mz{1-2^k\mz{1-\mz{1-2\mz{x-2^{-1}}}-\sum_{i=1}^m2^{-n_i+1}}}+\\
            &\mz{1-2^{k+1}\mz{x-\sum_{i=1}^m2^{-n_i}-2^{-1}}}}.
        \end{align*}
        Consider the cases $x\ge 2^{-1}$ and $x<2^{-1}$. 
        \item Let $1\notin V_\vphi$. Let $v$ be an evaluation map and $v(\vphi)=x.$ Then,
        \begin{align*}
            v(\xi)&=\mz{\mz{1-2^k\mz{1-\mz{1-2x}-\sum_{i=1}^m2^{-n_i+1}}}-\\
            &\mz{1-2^{k+1}\mz{x-\sum_{i=1}^m2^{-n_i}}}-z}.
        \end{align*}
        Consider the cases $x\ge 2^{-1}$ and $x<2^{-1}$. Similarly, the converse also follows.  
    \end{enumerate}
\end{proof}

\begin{lemma}[for Proposition~\ref{p:shift}, $V_{\alpha'}$, base case]\label{a:shift3}
    In the notation of the proof of Proposition~\ref{p:shift}:
    \begin{enumerate}
        \item if $1\notin V_\vphi$, then $$\xi=(\bot\from 2\alpha')\from(\bot\from2^2\alpha)\from (\bot\from r(\bot\from2\vphi))\from(\bot\from s(\bot\from 2\psi))$$ and $$\chi=(\bot\from2^2\alpha)\from(\bot\from 2\alpha')\from (\bot\from r(\bot\from2\vphi))\from(\bot\from s(\bot\from 2\psi))$$ satisfy $v(\xi)=v(\chi)=0$ for every evaluation function $v$;
        \item if $1\in V_\vphi\cap V_\psi$, then $$\xi=(\bot\from 2\alpha')\from(\bot\from2^2\alpha)\from 2(\bot\from 2\vphi)\from 2(\bot\from 2\psi)$$ and $$\chi=(\bot\from 2^2\alpha)\from(\bot\from2\alpha')\from 2(\bot\from 2\vphi)\from 2(\bot\from 2\psi)$$ satisfy $v(\xi)=v(\chi)=0$ for every evaluation function $v$.
    \end{enumerate}
\end{lemma}
\begin{lemma}[for Proposition~\ref{p:shift}, $V_{\alpha'}$, inductive step]\label{a:shift4}
    In the notation of the proof of Proposition~\ref{p:shift}:
    \begin{enumerate}
        \item if $1\notin V_\vphi$, then $\xi=(\bot\from 2^k\alpha'_k)\from(\bot\from2^{k+1}\alpha_{k+1})\from (\bot\from r(\bot\from2\vphi))\from(\bot\from s(\bot\from 2\psi))$ satisfies $v(\xi)=0$ for every evaluation function $v$;
        \item if $1\in V_\vphi\cap V_\psi$, then $$\xi=(\bot\from 2^k\alpha'_k)\from(\bot\from2^{k+1}\alpha_{k+1})\from 2^k(\bot\from 2\vphi)\from 2^k(\bot\from 2\psi)$$ and $$\chi=(\bot\from 2^{k+1}\alpha_{k+1})\from(\bot\from2^k\alpha'_k)\from 2^k(\bot\from 2\vphi)\from 2^k(\bot\from 2\psi)$$ satisfy $v(\xi)=v(\chi)=0$ for every evaluation function $v$.
    \end{enumerate}
\end{lemma}
\begin{lemma}[for Proposition~\ref{p:1in}]\label{a:1in}
    In the notation of the proof of Proposition~\ref{p:1in}, $$\xi=((\bot\from 2\alpha)\from (\bot\from 2^m\vphi_m))\from(\bot\from r(\bot\from 2^m\psi_m))$$ satisfies $v(\xi)=0$ for every evaluation function $v$.
\end{lemma}

\begin{lemma}[for Proposition~\ref{p:1inred}]\label{a:1inred}
    In the notation of the claim in the proof of Proposition~\ref{p:1inred}, $$\xi=(\bot\from2^{m-1}(\bot\from 2(\chi\from2^{-1})))\from (\bot\from r(\bot\from 2^m\chi_m))$$ satisfies $v(\xi)=0$ for every evaluation function $v$.
\end{lemma}
\begin{lemma}[for Proposition~\ref{p:1out}]\label{a:1out}
    In the notation of the proof of Proposition~\ref{p:1out}, $$\xi=\bot\from2^{k-1}(\bot\from 2\alpha)\from2^{k-n}(\bot\from 2^n\psi_n)\from(\bot\from r(\bot\from 2^k\vphi_k))$$ satisfies $v(\xi)=0$ for every evaluation function $v$.
\end{lemma}
\begin{lemma}[for Proposition~\ref{p:mid}]\label{a:mid}
    In the notation of the proof of Proposition~\ref{p:mid}, $$\xi=(\bot\from 2^k\alpha_k)\from 2^{k-n_m}(\bot\from 2^{n_m}\vphi_{n_m})\from(\bot\from r(\bot\from 2^t\psi_t))$$ satisfies $v(\xi)=0$ for every evaluation function $v$.
\end{lemma}
\begin{lemma}[for Proposition~\ref{p:nout}]\label{a:nout}
    In the notation of the proof of Proposition~\ref{p:nout}, $$\xi=\bot\from 2^{k-n}(\bot\from 2^n\alpha_n)\from2^{k-t}(\bot\from2^t\psi_t)\from(\bot\from r(\bot\from 2^k\vphi_k))$$ satisfies $v(\xi)=0$ for every evaluation function $v$.
\end{lemma}
\begin{lemma}[for Proposition~\ref{p:nin}]\label{a:nin}
    In the notation of the proof of Proposition~\ref{p:nin}, $$\xi=(\bot\from2^n\alpha_n)\from(\bot\from2^t\vphi_t)\from(\bot\from r(\bot\from 2^t\psi_t))$$ satisfies $v(\xi)=0$ for every evaluation function $v$.
\end{lemma}
\begin{lemma}[for Proposition~\ref{p:nin2}]\label{a:nin2}
    In the notation of the proof of Proposition~\ref{p:nin2}, $$\xi=\bot\from 2^kr(\bot\from2^j\vphi_j)\from 2^kr(\bot\from r(\bot\from 2^k\psi_k))\from 2^kr(\bot\from s(\bot\from 2^n\alpha_n))$$ satisfies $v(\xi)=0$ for every evaluation function $v$.
\end{lemma}
\begin{lemma}[for Proposition~\ref{p:redphi}, shifts]\label{a:redphi1}
    In the notation of the proof of Proposition~\ref{p:redphi}, assume that $S_k\vphi$ and $\neg(\bot\from 2^k\vphi_{k+1})$ are provably equivalent. Then $v(S_{k+1}\vphi)=v(\neg(\bot\from 2^{k+1}\vphi_{k+2}))$ for every evaluation function $v$.
\end{lemma}
\begin{lemma}[for Proposition~\ref{p:redphi}, main induction]\label{a:redphi2}
    In the notation of the proof of Proposition~\ref{p:redphi},
    \begin{align*}
        \xi&=(\bot\from 2^k\alpha'_k)\from (\bot\from 2^{n+k}\alpha_{n+k})\from 2^k(\bot\from 2^n\psi_n)\from(\bot\from r(\bot\from 2^n\vphi_n)),\\
        \chi&=(\bot\from 2^{n+k}\alpha_{n+k})\from (\bot\from 2^k\alpha'_k)\from(\bot\from r(\bot\from 2^n\vphi_n))
    \end{align*}
    satisfy $v(\xi)=v(\chi)=0$ for every evaluation function $v$.
\end{lemma}
\begin{lemma}[for Proposition~\ref{p:redpsi}]\label{a:redpsi}
    In the notation of the proof of Proposition~\ref{p:redpsi}, the formulas $\xi$ and $\chi$ defined there satisfy $v(\xi)=v(\chi)=0$ for every evaluation function $v$.
\end{lemma}
\begin{lemma}[for Proposition~\ref{p:only1}, first step]\label{a:only1a}
    For every evaluation function $v$, $v((\bot\from 2\psi)\from(\bot\from 2\vphi)\from2\alpha)=0$, where $\alpha=\vphi\from\psi$.
\end{lemma}
\begin{lemma}[for Proposition~\ref{p:only1}, case $k\le t$]\label{a:only1b}
    In the notation of the proof of Proposition~\ref{p:only1}, if $k\le t$, then $\xi=(\bot\from 2^k\alpha_k)\from(\bot\from 2^t\vphi_2)\from(\bot\from r(\bot\from 2^{t-1}\psi))$ satisfies $v(\xi)=0$ for every evaluation function $v$.
\end{lemma}
\begin{lemma}[for Proposition~\ref{p:only1}, case $k>t$]\label{a:only1c}
    In the notation of the proof of Proposition~\ref{p:only1}, if $k>t$, then $\xi=(\bot\from 2^k\alpha_k)\from 2^{k-n_m}(\bot\from 2^{n_m}\vphi_{n_m})\from (\bot\from r(\bot\from 2^w\psi_w))$ satisfies $v(\xi)=0$ for every evaluation function $v$.
\end{lemma}
\end{document}